\documentclass[a4paper, 12pt]{amsart} 
\usepackage[pagebackref, colorlinks=true, linkcolor=blue, citecolor=red]{hyperref}
\usepackage[inner=2.5cm,outer=2.5cm, bottom=3.2cm, marginparwidth=2cm]{geometry}
\usepackage{mathptmx,amssymb,amscd,latexsym, eulervm,enumitem} 
\usepackage{amsmath}
\usepackage{amsthm}
\usepackage{amsfonts}
\usepackage{calligra,mathrsfs}
\usepackage{tikz, tikz-cd}
\usetikzlibrary{positioning}
\usepackage[capitalize, nameinlink]{cleveref}

\newtheorem{thm}{Theorem}[section]
\newtheorem{lemma}[thm]{Lemma}
\newtheorem{cor}[thm]{Corollary}
\newtheorem{prop}[thm]{Proposition}
\newtheorem{mainthm}{Theorem}

\theoremstyle{definition}
\newtheorem{example}[thm]{Example}
\newtheorem{notation}[thm]{Notation}
\newtheorem{remark}[thm]{Remark}
\newtheorem{obs}[thm]{Observation}
\newtheorem{definition}[thm]{Definition}

\newtheorem{algo}[thm]{Algorithm}

\newtheorem{setup}[thm]{Setup}
\numberwithin{equation}{section}
\numberwithin{figure}{section}

\crefname{thm}{Theorem}{Theorems}
\crefname{mainthm}{Theorem}{Theorems}
\crefname{definition}{Definition}{Definitions}
\crefname{prop}{Proposition}{Propositions}
\crefname{lemma}{Lemma}{Lemmas}
\crefname{cor}{Corollary}{Corollaries}
\crefname{obs}{Observation}{Observations}
\crefname{setup}{Setup}{Setups}
\crefname{notation}{Notation}{}
\crefname{algo}{Algorithm}{Algorithms}

\newcommand{\mcA}{{\mathcal{A}}}
\newcommand{\mcF}{{\mathcal{F}}}
\newcommand{\mcJ}{{\mathcal{J}}}
\newcommand{\mcL}{{\mathcal{L}}}
\newcommand{\mcR}{{\mathcal{R}}}
\newcommand{\mcS}{{\mathcal{S}}}
\newcommand{\mfM}{{\mathfrak{m}}}

\newcommand{\mbbZ}{{\mathbb{Z}}}
\newcommand{\mbfa}{{\mathbf{a}}}
\newcommand{\mbfb}{{\mathbf{b}}}
\newcommand{\mbfc}{{\mathbf{c}}}
\newcommand{\mbfe}{{\mathbf{e}}}

\newcommand{\al}{{\alpha}}
\newcommand{\be}{{\beta}}
\newcommand{\de}{{\delta}}
\newcommand{\ga}{{\gamma}}

\newcommand{\lcm}{\mathrm{lcm}}

\newcommand{\Sylv}{\mathrm{Sylv}}
\newcommand{\reltype}{\mathrm{reltype}}
\newcommand{\depth}{\mathrm{depth}}

\newcommand{\kk}{{\Bbbk}}

\title{The Rees Algebra of a monomial ideal}

\begin{document}

\author[J. J.\,Ramirez]{Juan J.~Ramirez}
\address{Department of Mathematics\\University of Notre Dame\\Notre Dame, IN\\USA}
\email{jramir23@nd.edu}

\begin{abstract}
     Let $I$ be a monomial ideal in a polynomial ring over a field. We show that the defining ideal of the Rees algebra of $I$ is generated by Sylvester forms, providing a new perspective on determining the defining equations of the Rees algebra. As a consequence, we present an algorithm that provides an explicit minimal generating set for the defining ideal whenever $I$ is an $\mfM$-primary monomial almost complete intersection.
\end{abstract}
\maketitle

\section{Introduction}\label{sec:intro} 
Let $R$ be a Noetherian commutative ring and $I$ an $R$-ideal. The Rees algebra of $I$, $\mcR(I) = \bigoplus_{k=0}^\infty I^k$, is a classical and foundational object in commutative algebra. This algebra plays an important role in several areas such as multiplicity theory, rational maps, geometric modeling, resolution of singularities, and algebraic statistics. 

The problem of finding an explicit description for the defining ideal $\mcJ$ of $\mcR(I)$ has been extensively studied by several researchers and also arises naturally in each of the areas above; see \cite{RS,S,C-RPU,CPWI,CPWII} for a small sample of some recent progress. Prominent examples in this direction include \cite{UV,MU} for linearly presented height 2 perfect ideals and \cite{KPU} for linearly presented height three Gorenstein ideals. Despite this progress, determining the defining equations of $\mcR(I)$ for an arbitrary ideal $I$ is a difficult problem and surprisingly remains open even for some three-generated ideals in $\kk[x_1,x_2]$. Much of the work done typically requires one to impose additional assumptions on the first syzygies of $I$, the $G_d$-condition, or Cohen-Macaulayness of $\mcR(I)$. 

In this article, we focus on monomial ideals $I$ in a polynomial ring $R = \kk[x_1,\dots,x_d]$ over a field $\kk$. Recall that due to a result of Taylor, see \cite{T}, a generating set for the defining ideal $\mcJ$ of $\mcR(I)$ for a monomial ideal $I$, is given by an \textit{infinite} set of binomial equations. This observation was used by Villarreal \cite{V} to provide a combinatorial description of the defining equations of the Rees algebra of a quadratic square-free monomial ideal (edge ideal). Since then, there have been many generalizations of Villarreal's work to square-free monomial ideals of arbitrary degree in \cite{FL,AF,Shen} that highlight a close connection between the combinatorics of graphs and the defining equations of $\mcR(I)$. Because the Rees algebra encodes asymptotic properties of an ideal, it becomes a fundamental object in studying the behavior of syzygies for powers of ideals. The study of free resolutions and syzygies of powers of monomial ideals, especially edge ideals, has gained much interest and continues to be an active area in commutative algebra with several open problems; see, for example, \cite{C-R,HH,BBH, JASY}.  

We consider the Rees algebra $\mcR(I)$ for a monomial ideal $I = (f_1,\dots,f_n)$ and investigate the structure of its defining ideal $\mcJ$. That is, we investigate the problem of providing a minimal generating set for $\mcJ$, the kernel of the homogeneous map $\Phi: R[T_1,\dots,T_n]\twoheadrightarrow \mcR(I)$. Our first main result provides a unified approach to describing the defining equations for the Rees algebra of an arbitrary monomial ideal.

\begin{mainthm}\label{thm:mainThm}
    For a monomial ideal $I$, the defining equations of $\mcR(I)$ are obtained recursively via iterated Sylvester forms.
\end{mainthm} 

The idea behind this approach was inspired by the work done in \cite{CHW,ST,BST} where the authors provide algorithms using the technique of Sylvester forms to recursively give all the defining equations of $\mcR(I)$ after imposing strong assumptions on the ideal $I$. For instance, when $I$ is a uniform monomial ideal \cite{ST,BST} and whenever $I$ is an almost linearly presented height 2 perfect ideal over $\kk[x_1,x_2]$ \cite{CHW}. Philosophically, Sylvester forms are a step-by-step procedure that uses known low-degree defining equations to construct new high-degree defining equations. Therefore, a significant and natural question to ask is whether the defining equations of the Rees algebra are obtained by Sylvester forms. \cref{thm:mainThm} provides a positive answer to this question and states that indeed all monomial ideals benefit from this approach. In \cref{def:SylvForm} we recall the definition of Sylvester forms in the way we will make use of them. For a more classical or general definition, see \cite{HSV}. 

An initial step in providing the defining equations explicitly or describing the defining ideal of $\mcR(I)$ is often to bound the degrees of the defining equations. Since \cref{thm:mainThm} is a recursive procedure, we explore the problem of bounding the relation type of a monomial ideal using Sylvester forms in \cref{sec:MonACI}. In particular, we consider $\mfM-$primary monomial almost complete intersections and a special family of linearly presented monomial ideals. Moreover, using Sylvester forms, we recover the following result, which also appears in \cite{CDG}, providing a bound on the relation type for a square-free Veronese ideal:

\begin{mainthm}\label{mainthm:VerIdeal}
    Let $I$ be a square-free Veronese ideal. The Rees algebra $\mcR(I)$ is defined by equations of degree at most two.
\end{mainthm}

Therefore, Sylvester forms do indeed allow one to predict features of the defining equations of $\mcR(I)$. For $I$ an $\mfM-$primary monomial almost complete intersection, we provide significantly more than degree bounds: we provide a concrete algorithm that determines the defining ideal of $\mcR(I)$. Furthermore, we prove the following:

\begin{mainthm}\label{mainthm:MonACI}
    For $I = (x_1^{h_1},x_2^{h_2},\dots,x_d^{h_d},x_1^{b_1}x_2^{b_2}\dots x_d^{b_d})$, \cref{algo:MonACI} provides an explicit minimal generating set for the defining ideal of $\mcR(I)$.
\end{mainthm}

Our algorithm is a step-by-step procedure that begins with the linear equations of $\mcR(I)$ and carefully constructs equations degree-by-degree to first produce a finite generating set. In the process, some nonminimal equations are possibly constructed. However, using the structure of the defining ideal in this setting, we argue that the procedure is efficient when implemented in practice. Once a finite generating set has been constructed, the algorithm then discards nonminimal equations by a simple criterion and hence produces an explicit minimal generating set for the defining ideal of $\mcR(I)$. 

We demonstrate the optimality of our algorithm by giving a closed formula for the defining equations in the following special case.

\begin{mainthm}\label{mainthm:TreVars}
    Let $I = (x_1^{2n+1},x_2^{2n+1},x_3^{2n+1},x_1^nx_2^nx_3)$ for $n\geq 1$. Then \cref{algo:MonACI} provides a closed formula for a minimal generating set of $\mcJ$.
\end{mainthm}

Our results also have substantial consequences beyond the setting of monomial ideals. Recently, Polini-Ulrich-Weaver \cite{PUW} showed that after imposing some additional assumptions on a height three Gorenstein ideal $I$, the defining equations of $\mcR(I)$ can be obtained from the defining equations of $\mcR(I_1(\varphi))$ whenever $I_1(\varphi)$ is an $\mfM-$primary monomial almost complete intersection. Here, $I_1(\varphi)$ is the ideal of entries of a minimal presentation matrix of $I$. Furthermore, by \cref{mainthm:MonACI}, we have that \cref{algo:MonACI} can be extended to algorithms for defining equations of Rees algebras in more general settings.

We note that the Rees algebra of an $\mfM-$primary monomial almost complete intersection has previously been studied in \cite{ST,CD,BST,LS}. Although the defining equations were determined for the $d=2$ case in \cite{CD} and the uniform case in \cite{ST,BST}, these assumptions are restrictive and a general algorithm to construct the defining equations remained unknown; \cref{mainthm:MonACI} provides a complete solution for the general case. The approach of Sylvester forms has also been useful in extracting homological information of $\mcR(I)$. In \cite{ST,BST}, the authors are able to bound the depth of $\mcR(I)$ by showing that a free resolution of iterated Sylvester forms can be realized as iterated mapping cones of successive quotient ideals. Part of the motivation to study these ideals is a conjecture of Vasconcelos in \cite{HSVII} that the Rees algebra of an $\mfM-$primary monomial almost complete intersection is almost Cohen-Macaulay, that is, $\depth(\mcR(I)) \geq \dim(\mcR(I))-1$. This conjecture was confirmed in \cite{CD,BST} for their respective settings and later settled in full generality by Lin and Shen in \cite{LS}.

Much of our work depends on being able to realize reduced Koszul relations as Sylvester forms, suggesting that our framework has broader applications. In \cref{sec:MultiRees}, we briefly describe applications to the defining ideal of the multi-Rees algebra. 

While the Rees algebra captures the asymptotic properties of an ideal, the multi-Rees algebra captures the asymptotic properties of products of ideals. For a family of ideals $I_1,\dots, I_r$ in $R$, the multi-Rees algebra, denoted by $\mcR(I_1,\dots,I_r)$, is the multigraded $R-$subalgebra $R[I_1t_1,\dots, I_rt_r]$ of the polynomial ring $R[t_1,\dots,t_r]$. The problem of describing the defining ideal of $\mcR(I_1,\dots,I_r)$ is again a central problem and has gained much interest in recent years; see, for example, \cite{LP,CLS,DJ,CFGLLLM}. In contrast to the ordinary Rees algebra, the multi-Rees algebra is far more complex and obscure. We show that our approach to describing the defining equations for the Rees algebra of a monomial ideal also applies to the defining equations for the multi-Rees algebra of a family of monomial ideals. Namely, we prove the following:

\begin{mainthm}\label{mainthm:MultiRees}
    For a family of monomial ideals $I_1,\dots, I_r$ in $R$, the defining equations of the multi-Rees algebra, $\mcR(I_1,\dots,I_r)$, are obtained recursively via iterated Sylvester forms.
\end{mainthm}

Once we carefully extend our framework of Sylvester forms to the multigraded setting, our proof of \cref{mainthm:MultiRees} follows by an argument similar to the proof of \cref{thm:mainThm}.

\subsection*{Organization} In \cref{Sec:SylvForm} we recall some preliminaries and present basic results concerning Sylvester forms as they fit into our discussion. In \cref{sec:MainResult} we prove \cref{thm:mainThm} which applies to any monomial ideal. We then apply our approach in \cref{sec:MonACI} to study $\mfM-$primary monomial almost complete intersections and some linearly presented monomial ideals. In particular, we prove \cref{mainthm:VerIdeal}, \cref{mainthm:MonACI}, and \cref{mainthm:TreVars}. We conclude with \cref{sec:MultiRees} where we recall the definition of the multi-Rees algebra and extend our discussion to prove \cref{mainthm:MultiRees}.

\section{Preliminaries}\label{Sec:SylvForm}
The goal of this section is to introduce Sylvester forms and layout the preliminaries needed to prove our first main result. Throughout we let $R = \kk[x_1,\dots,x_d]$ be a polynomial ring in $d$ variables over a field $\kk$ and $I = (f_1,\dots, f_n)$ an $R$-ideal minimally generated by forms $f_i$. Let $\mfM = (x_1,\dots,x_d)\subset R$ denote the unique homogeneous maximal ideal. 

\subsection{Rees algebras and their defining equations} The \textbf{Rees algebra} of $I$, denoted $\mcR(I)$, is the subring $R[f_1t,\dots,f_nt]$ of the polynomial ring $R[t]$. Let $B = R[T_1,\dots,T_n]$ be a standard graded ring by setting $\deg(T_i) = 1$ and consider the epimorphism \[ \Phi: B \twoheadrightarrow \mcR(I) = R[f_1t,\dots,f_nt], \quad T_i \mapsto f_it.
\] The ideal $\mcJ = \ker \Phi \subset B$ is known as the \textbf{defining ideal} of $\mcR(I)$ and the generators in a minimal generating set for $\mcJ$ are known as the \textbf{defining equations} of $\mcR(I)$. Notice that the ideal $\mcJ$ is a graded ideal with respect to the $T-$grading, therefore, $\mcJ = \bigoplus_{i = 1}^\infty \mcJ_i$. It is often difficult to determine the defining equations explicitly and a critical step towards this, is computing or bounding the degrees of the equations. An important invariant in this direction is the \textbf{relation-type} of $I$, denoted as $\reltype(I)$, which is the least $r$ such that $\mcJ = \mcJ_1+\dots +\mcJ_r$. Put a different way, the relation-type is the highest $T-$degree of a minimal homogeneous generator of $\mcJ$.

Whenever $I = (f_1,\dots,f_n)$ is minimally generated by forms $f_i$ of the same degree, the rings $B$ and $\mcR(I)$ have a natural bigraded structure by setting $\deg(x_i) = (1,0)$ and $\deg(T_i) = (0,1)$. Therefore, the defining ideal, $\mcJ = \bigoplus_{i,j\geq 0}\mcJ_{(i,j)}$, is a bigraded ideal and in this context, we say that $I$ is of \textbf{fiber-type} if $\mcJ$ is generated in bidegrees $(*,1)$ and $(0,*)$. We call the generators of bidegree $(0,*)$ the \textbf{fiber equations} of $I$.

The \textbf{symmetric algebra} $\mcS(I)$ is another blow-up algebra and commonly appears in the study of $\mcR(I)$ as the map $\Phi$ factors through $\mcS(I)$ resulting in the exact sequence of $B-$modules \[
0 \rightarrow \mcA \rightarrow \mcS(I) \rightarrow \mcR(I) \rightarrow 0.
\] We write $\mcL$ for the defining ideal of $\mcS(I)$ and remark that the $B-$module $\mcA = \mcJ/\mcL$ and therefore is very often studied when one is investigating the defining ideal $\mcJ$. The ideal $\mcL$ is typically well understood since it is generated by the entries of the row vector $\begin{bmatrix}
    T_1 & \dots & T_n
\end{bmatrix}\cdot \varphi$, where $\varphi$ is a minimal presentation matrix of the ideal $I = (f_1,\dots,f_n)$. It is clear that $\mcL \subset \mcJ$ and whenever $\mcL = \mcJ$, the ideal $I$ is said to be of \textbf{linear type}, i.e., the natural map $\mcS(I) \twoheadrightarrow \mcR(I)$ is an isomorphism and $\reltype(I) = 1$. Some examples of ideals of linear type include complete intersection ideals, or more generally, ideals generated by a $d-$sequence \cite{H}. However, arbitrary ideals are typically not of linear type, hence the considerably large amount of open problems related to describing the defining ideal $\mcJ$. Throughout our work, the generators belonging to $\mcL = \mcJ_1$ will be referred to as the \textbf{linear equations} of $\mcR(I)$, regardless of minimality. We will often refer to generators of $\mcJ$ as equations of $\mcJ$.

In this paper, we are interested in the problem of determining the defining equations of the Rees algebra of a monomial ideal $I$. Throughout the rest of this article, we consider the ideal $I = (f_1,\dots,f_n)$ to be an $R$-ideal minimally generated by monomials $f_i$ in $R$, not necessarily of the same degree. In our first main result, \Cref{thm:SylvFormMainThm}, we show that for any monomial ideal $I$, the defining ideal $\mcJ$ of the Rees algebra $\mcR(I)$ is generated by iterated Sylvester forms and the first syzygies of $I$. In order to define Sylvester forms as used in our context, we first need to fix some notation.

If $ \al = (\al_1,\dots,\al_d)$ is a sequence of nonnegative integers, we let $x^{\al}$ denote the corresponding monomial $x_1^{\al_1} \dots x_d^{\al_d}$ in $R$. Recall that given two monomials $m = x^{\al}$ and $n = x^{\be}$, their greatest common divisor is obtained as \[\gcd(m,n) = x_1^{\min\{\al_1,\be_1\}}\dots x_d^{\min\{\al_d,\be_d\}}.\] For simplicity, we will often write $(m,n)$ instead of $\gcd(m,n)$. 

For a sequence $\textbf{a} = (a_1,\dots,a_t)$ of indices $a_i$ in $\{1,\dots,n\}$, let $f_{\textbf{a}}$ denote the corresponding product $f_{a_1}\dots f_{a_t}$ and $T_{\textbf{a}}$ the product $T_{a_1}\dots T_{a_t}$ in the ring $B$. Given two sequences $\textbf{a}$ and $\textbf{b}$ of the same length $t$, denote by $E_{\textbf{a},\textbf{b}}$ the \textbf{reduced} (or divided) \textbf{Koszul relation} of $f_{\textbf{a}}, f_{\textbf{b}}$, \[E_{\textbf{a},\textbf{b}}=\frac{f_{\textbf{b}}}{(f_{\textbf{a}},f_{\textbf{b}})}T_{\textbf{a}}-\frac{f_{\textbf{a}}}{(f_{\textbf{a}},f_{\textbf{b}})}T_{\textbf{b}},\] in $B$ of $T$-degree $t$. Let \[\Lambda = \left\{E_{\textbf{a},\textbf{b}}\mid \textbf{a},\textbf{b} \text{ sequences of length } t \geq 1\right\}\] be the set of all possible reduced Koszul relations among the products of generators of $I$. Since $I$ is a monomial ideal, it is well known that the set $\Lambda$ generates the defining ideal of $\mcR(I)$. Although this provides a description of $\mcJ$, such a generating set is \textit{infinite}. In this paper, we address the problem of providing a \textit{finite} generating set and, in some cases, even a minimal generating set. 

In our discussion, we will view $\mcJ$ as generated by the elements of $\Lambda$. We may assume that the terms of $E_{\textbf{a},\textbf{b}}$ have no common factors. Additionally, note that any re-ordering of the sequences \textbf{a} and \textbf{b} does not affect the generator $E_{\textbf{a},\textbf{b}}$.

\subsection{Sylvester forms} We now define some terminology that we will use throughout our discussion. 

\begin{definition}\label[definition]{def:SylvForm}
    Let $E_{\textbf{a},\textbf{b}}$ and $E_{\textbf{c},\textbf{e}}$ be relations in $\Lambda$ for sequences $\textbf{a}$, $\textbf{b}$ of length $s$ and $\textbf{c}$, $\textbf{e}$ of length $t$. Then \[\begin{bmatrix}
        E_{\textbf{a},\textbf{b}}\\
        E_{\textbf{c},\textbf{e}}
    \end{bmatrix} = \underset{M}{\underbrace{\begin{bmatrix}
        \frac{f_{\textbf{b}}}{(f_{\textbf{a}},f_{\textbf{b}})C}T_{\textbf{a}} & -\frac{f_{\textbf{a}}}{(f_{\textbf{a}},f_{\textbf{b}})D}T_{\textbf{b}}\\
        -\frac{f_{\textbf{c}}}{(f_{\textbf{c}},f_{\textbf{e}})C}T_{\textbf{e}} & \frac{f_{\textbf{e}}}{(f_{\textbf{c}},f_{\textbf{e}})D}T_{\textbf{c}}
    \end{bmatrix}}}\begin{bmatrix}
        C\\
        D
    \end{bmatrix},\] for $C = \left(\frac{f_{\textbf{b}}}{(f_{\textbf{a}},f_{\textbf{b}})},\frac{f_{\textbf{c}}}{(f_{\textbf{c}},f_{\textbf{e}})}\right)$ and $ D = \left(\frac{f_{\textbf{a}}}{(f_{\textbf{a}},f_{\textbf{b}})},\frac{f_{\textbf{e}}}{(f_{\textbf{c}},f_{\textbf{e}})}\right)$. The \textbf{Sylvester form} of $E_{\textbf{a},\textbf{b}}$, $E_{\textbf{c},\textbf{e}}$ relative to $C$, $D$ is the determinant of the $2\times 2$ content matrix $M$,\[\det(M) = \frac{f_{\textbf{b}}f_{\textbf{e}}}{(f_{\textbf{a}},f_{\textbf{b}})(f_{\textbf{c}},f_{\textbf{e}})CD}T_{\textbf{a}}T_{\textbf{c}}-\frac{f_{\textbf{a}}f_{\textbf{c}}}{(f_{\textbf{a}},f_{\textbf{b}})(f_{\textbf{c}},f_{\textbf{e}})CD}T_{\textbf{b}}T_{\textbf{e}}\] which we denote by $\Sylv(E_{\textbf{a},\textbf{b}},E_{\textbf{c},\textbf{e}})$. 
\end{definition}

As mentioned in the introduction, our definition is only a special case of what is commonly defined as a Sylvester form in the literature. A particular difference is that we only consider Sylvester forms of binomial relations in our work, and because we are interested in the generators of $\mcJ$ that are minimal, we make the factors $C$ and $D$ explicit. Sylvester forms are reminiscent of the classical \textit{Jacobian duals} and \textit{Northcott ideals}.

\begin{remark}\label[remark]{rem:Lambda}
    Let $E_{\textbf{a},\textbf{b}}$, $E_{\textbf{c},\textbf{e}}$ be elements of $\Lambda$. 
    \begin{enumerate}
        \item\label{item:Sylv1} The order in which we take the Sylvester form does not change the equation. That is,  \[\Sylv(E_{\textbf{a},\textbf{b}},E_{\textbf{c},\textbf{e}}) = \Sylv(E_{\textbf{c},\textbf{e}},E_{\textbf{a},\textbf{b}}).\]
        \item\label{item:Sylv2} If the $T-$degree of $E_{\textbf{a},\textbf{b}}$ is $\delta$ and the $T-$degree of $E_{\textbf{c},\textbf{e}}$ is $\lambda$, then the $T-$degree of $\Sylv(E_{\textbf{a},\textbf{b}})$ is $(\delta+\lambda)$.
        \item\label{item:Sylv3} The set $\Lambda$ is closed under taking Sylvester forms. Moreover, reduced Koszul relations are Sylvester forms.
    \end{enumerate}
\end{remark}

\cref{item:Sylv1,item:Sylv2} follow from the definition of a Sylvester form in \cref{def:SylvForm} and \cref{item:Sylv3} will follow from the proof of \cref{thm:SylvFormMainThm}. However, it is clear that $\Sylv(E_{\textbf{a},\textbf{b}},E_{\textbf{c},\textbf{e}})$ belongs to the defining ideal $\mcJ$.

From \cref{item:Sylv2}, notice that Sylvester forms provide an approach which takes low-degree equations and constructs higher-degree equations. It is therefore natural to wonder if one can determine when the equations given by Sylvester forms are minimal. Below, we provide a necessary condition that can be checked directly. 

\begin{prop}\label[prop]{prop:SylvCD}
    Let $E_{\mathbf{a},\mathbf{b}}$, $E_{\mathbf{c},\mathbf{e}}$ be in $\Lambda$. Then $\Sylv(E_{\mathbf{a},\mathbf{b}},E_{\mbfc,\mbfe})$ is nonminimal if \[C = \left(\frac{f_{\mbfb}}{(f_{\mbfa,\mbfb})},\frac{f_{\mbfc}}{(f_\mbfc,f_\mbfe)}\right) = 1 \quad \text{or }\quad  D = \left(\frac{f_{\mbfa}}{(f_\mbfa,f_\mbfb)},\frac{f_\mbfe}{(f_\mbfc,f_\mbfe)}\right)=1.\]
\end{prop}
\begin{proof}
    For $\Sylv(E_{\textbf{a},\textbf{b}},E_{\textbf{c},\textbf{e}})$, the factors $C$ and $D$ are as defined in \cref{def:SylvForm}. Suppose that $C$ equals $1$. Then \[\Sylv(E_{\textbf{a},\textbf{b}},E_{\textbf{c},\textbf{e}}) = \frac{f_{\textbf{b}}f_{\textbf{e}}}{(f_{\textbf{a}},f_{\textbf{b}})(f_{\textbf{c}},f_{\textbf{e}})D}T_{\textbf{a}}T_{\textbf{c}}-\frac{f_{\textbf{a}}f_{\textbf{c}}}{(f_{\textbf{a}},f_{\textbf{b}})(f_{\textbf{c}},f_{\textbf{e}})D}T_{\textbf{b}}T_{\textbf{e}}\] and notice that $f_{\textbf{e}}$ is divisible by $(f_{\textbf{c}},f_{\textbf{e}})D$ and $f_{\textbf{a}}$ by $(f_{\textbf{a}},f_\textbf{b})D$. Therefore, we may rewrite the equation above as the linear combination \[
    \left(\frac{f_{\textbf{e}}}{(f_{\textbf{c}},f_{\textbf{e}})D}T_\textbf{c}\right)E_{\textbf{a},\textbf{b}}+\left(\frac{f_{\textbf{a}}}{(f_\textbf{a},f_\textbf{b})D}T_{\textbf{b}}\right)E_{\textbf{c},\textbf{e}}
    \] and thus, the equation $\Sylv(E_{\textbf{a},\textbf{b}},E_{\textbf{c},\textbf{e}})$ is nonminimal in $\mcJ$.
    
    Whenever $D = 1$, the argument is identical.
\end{proof}

\begin{remark}
    The converse to the above proposition does not necessarily hold. That is, you may have a nonminimal Sylvester form $\Sylv(E_{\mbfa,\mbfb},E_{\mbfc,\mbfe})$, whose factors $C$ and $D$ are not 1. An instance where this occurs is given in \cref{rem:Converse}.
\end{remark}

We now present an example appearing in \cite{V} and illustrate how to take Sylvester forms of those explicit defining equations. Note that $Q$, the only nonlinear equation of $\mcR(I)$, can be constructed as a Sylvester form. The content of \cref{thm:SylvFormMainThm} is essentially that for any monomial ideal $I$, all nonlinear equations of $\mcR(I)$ can be constructed in this manner.

\begin{example}\label[example]{ex:SylvForm}
    Let $R = \kk[x_1,\dots ,x_7]$ and consider the ideal $I$ generated minimally by monomials $f_1 = x_1x_2x_3$, $f_2 = x_2x_4x_5$, $f_3 = x_5x_6x_7$ and $f_4 = x_3x_6x_7$. The defining ideal $\mcJ$ is generated minimally by the following equations: 
    
    \begin{center}
    \begin{tikzpicture}[squarenode/.style={rectangle, draw=gray!60, fill=gray!5, very thick, minimum size=7mm}]
        \node[squarenode] (L1) {$L_1 = x_3T_3-x_5T_4$};
        \node[squarenode] (L2) [right=.25cm of L1]{$L_2 = x_6x_7T_1-x_1x_2T_4$};
        \node[squarenode] (L3) [right=.25cm of L2]{$L_3 = x_6x_7T_2-x_2x_4T_3$};
        \node[squarenode] (L4) [below=.25cm of L1]{$L_4 = x_4x_5T_1-x_1x_3T_2$};
        \node[squarenode] (Q) [right=.5cm of L4]{$Q = x_4T_1T_3-x_1T_2T_4$};
        \draw[->, line width = .25mm, red] (L1.south east) -- (Q.north west);
        \draw[->, line width = .25mm, red] (L4.east) -- (Q.west);
    \end{tikzpicture}
    \end{center} The equations $L_1$, $L_2$, $L_3$, and $L_4$ arise directly from the first syzygies of $I$. Notice that \[
    \begin{bmatrix}
        L_1\\
        L_4
    \end{bmatrix} = \underset{M}{\underbrace{\begin{bmatrix}
        T_3 & -T_4\\
        -x_1T_2 & x_4T_1
    \end{bmatrix}}}\begin{bmatrix}
        x_3\\
        x_5
    \end{bmatrix}
    \] and therefore $\det M = \Sylv(L_1,L_4)$, the Sylvester form of the linear equations $L_1$ and $L_4$, is equal to the quadratic equation $Q$ given above. This is indicated by the red arrows.
\end{example}

It is clear from this example that working with $\Lambda$, the generating set given by all possible reduced Koszul relations, is far from optimal. Indeed, the number of equations in $\Lambda$ of each $T-$degree grows with the number of generators of $I^k$. The necessary condition on minimality of equations that is given in \cref{prop:SylvCD} will help eliminate the redundancies in $\Lambda$.

As we noted in the introduction, Sylvester forms have also been used to produce a free $B-$resolution of $\mcR(I)$ in some cases. In particular, for the case of \textbf{uniform monomial ideals}, $I = (x_1^a,x_2^a,\dots,x_d^a,x_1^bx_2^b \dots x_d^b)$, it was shown in \cite{ST,BST} that recursively taking Sylvester forms produces a minimal generating set of $\mcJ$. Thus, from the following proposition, a standard iterated mapping cone construction provides a free $B-$resolution of $\mcR(I)$.

\begin{prop}\label{prop:SylvMappingCone}
    Let $E_{\mbfa,\mbfb}$ $E_{\mbfc,\mbfe}$ be in $\Lambda$ and let $\Sylv$ denote the Sylvester form $\Sylv(E_{\mbfa,\mbfb},E_{\mbfc,\mbfe})$. Suppose that $C$ and $D$, relative to $\Sylv$, form a regular sequence in $B$. If $E_{\mbfa,\mbfb}$, $E_{\mbfc,\mbfe}$ form a regular sequence, then \[(E_{\mbfa,\mbfb},E_{\mbfc,\mbfe}):\Sylv = (C,D).\] In particular, a free $B-$resolution of the quotient ring $B/(E_{\mbfa,\mbfb},E_{\mbfc,\mbfe},\Sylv)$ is given by a mapping cone on the exact sequence $0 \rightarrow B/(C,D)\rightarrow B/(E_{\mbfa,\mbfb},E_{\mbfc,\mbfe})\rightarrow B/(E_{\mbfa,\mbfb},E_{\mbfc,\mbfe},\Sylv)\rightarrow 0$.
\end{prop}
\begin{proof}
    The general statement follows from \cite[Lemma 2.2]{ST}.
\end{proof}

\subsection{A simple GCD formula} We recall a simple decomposition for the greatest common divisor of a product of monomials in $R$. Although the statement and proof are simple, it is ultimately what allows us to realize reduced Koszul relations as Sylvester forms and vise-versa.

\begin{prop}\label[prop]{prop:MonDecomp}
    Let $m,n,p,$ and $q$ be monomial in $R$. Then there is a decomposition: \[
    \left(mn,pq\right) = \left(m,p\right)\left(n,q\right) \left(\frac{m}{(m,p)},\frac{q}{(n,q)}\right)\left(\frac{p}{(m,p)},\frac{n}{(n,q)}\right)
    \]
\end{prop}
\begin{proof}
    Write $m = x^\al$, $n = x^\be$, $p = x^\ga$, and $q = x^\delta$. Let $M_i = \min\{\al_i,\ga_i\}$ be the $i-$th component of $(m,p)$ and $N_i = \min\{\be_i,\de_i\}$ be the $i-$th component of $(n,q)$. Note that it is enough to check the statement component-wise. That is, the claim is equivalent to showing that 
    \begin{align}\label{align:gcd}
        \min\{\al_i+\be_i,\ga_i+\de_i\} = M_i+N_i+\min\{\al_i-M_i,\de_i-N_i\}+\min\{\ga_i-M_i,\be_i-N_i\}
    \end{align} for each $1 \leq i \leq d$. By symmetry, there are two cases, depending on the choice of $M_i$ and $N_i$, that are fairly simple to check:
    
    \noindent\underline{Case 1}: Suppose that $M_i = \al_i$ and $N_i = \be_i$. Then $\min\{\al_i+\be_i,\ga_i+\de_i\} = M_i+N_i$. On the other hand, $\min\{\al_i-M_i,\de_i-N_i\}$ and $\min\{\ga_i-M_i,\be_i-N_i\}$ are zero. Therefore, \cref{align:gcd} holds.

    \noindent\underline{Case 2}: Suppose that $M_i = \al_i$ and $N_i = \de_i$. Then $\min\{\al_i-M_i,\de_i-N_i\}$ is zero and rewriting \cref{align:gcd}, we get \[
    \min\{\al_i-M_i+\be_i-N_i,\ga_i-M_i+\de_i-N_i\} = \min\{\ga_i-M_i,\be_i-N_i\}
    \] which indeed holds.
\end{proof}

\section{The defining equations of $\mcR(I)$}\label{sec:MainResult}

This section is dedicated to proving that all reduced Koszul relations among the products of generators of a monomial ideal $I$ are Sylvester forms. The results of this section are for arbitrary monomial ideals, not necessarily generated in a single degree. Therefore, the degree of an equation $E_{\mbfa,\mbfb}$ refers to the $T-$degree.

Recall that $I$ is a monomial ideal and $\Lambda$ is the set of all  possible reduced Koszul relations of products of the generators of $I$. For given sequences $\mathbf{u} = (u_1,\dots,u_t)$ and $\mathbf{v} = (v_1,\dots,v_t)$ of length $t$, we make the following observation for nonlinear equations $E_{\mathbf{u},\mathbf{v}}$ in $\Lambda$.

\begin{obs}\label[obs]{obs:decomp}
    Let $\mbfa = (a_{i_1},\dots,a_{i_\ell})$, $\mbfb = (b_{j_1},\dots,b_{j_\ell})$ be some length $1 \leq \ell <t$ subsequences of $\mathbf{u}$  and $\mathbf{v}$ respectively. We may re-order the sequences $\mathbf{u}$ and $\mathbf{v}$ to assume that $\mbfa = (a_1,\dots,a_\ell)$ and $\mbfb = (b_1,\dots,b_\ell)$. Re-ordering this way does not change the equation $E_{\mathbf{u},\mathbf{v}}$, though it does allow for ease of book-keeping throughout, especially when taking iterated Sylvester forms. 
\end{obs}

\begin{thm}\label{thm:SylvFormMainThm}
    Let $I$ be a monomial ideal. The defining equations of $\mcR(I)$, are obtained recursively via Sylvester forms.
\end{thm}
\begin{proof}
    We shall show that all reduced Koszul relations belonging to $\Lambda$ may be realized as Sylvester forms. In particular, every equation of degree $t$ may be realized as the Sylvester form of a degree $t-1$ equation and a degree $1$ equation (a linear equation).

    Let $E_{\mathbf{u},\mathbf{v}}$ be a degree $t$ equation in $\Lambda$ for sequences $\mathbf{u} = (u_1,\dots,u_t)$ and $\mathbf{v} = (v_1,\dots,v_t)$. We may assume that $t\geq 2$ otherwise $E_{\mathbf{u},\mathbf{v}}$ is a linear equation and therefore arises via the first syzygies of $I$. Let $\mbfa = (u_1,\dots, u_\ell)$ and $\mbfb = (v_1,\dots, v_\ell)$ be some proper subsequences of $\mathbf{u}$ and $\mathbf{v}$ respectively. Then there exists sequences $\mbfc = (u_{\ell+1},\dots, u_t)$ and $\mbfe = (v_{\ell+1},\dots, v_t)$ such that \[f_{\mathbf{u}}=f_\mbfa f_\mbfc, \quad f_{\mathbf{v}} = f_{\mbfb}f_{\mbfe}, \quad \text{and }\quad T_{\mathbf{u}} = T_{\mbfa}T_{\mbfc}, \quad T_{\mathbf{v}} = T_{\mbfb}T_{\mbfe}.\]  The claim follows once we show that $E_{\mathbf{u},\mathbf{v}} = \Sylv(E_{\mbfa,\mbfb},E_{\mbfc,\mbfe})$. Indeed, we have that 
    \begin{align*}
        E_{\mathbf{u},\mathbf{v}} &= \frac{f_\mathbf{v}}{(f_\mathbf{u},f_{\mathbf{v}})}T_\mathbf{u}-\frac{f_\mathbf{u}}{(f_\mathbf{u},f_\mathbf{v})}T_\mathbf{v}\\
        &=\frac{f_\mbfb f_\mbfe}{(f_\mbfa f_\mbfc,f_\mbfb f_\mbfe)}T_\mbfa T_\mbfc-\frac{f_\mbfa f_\mbfc}{(f_\mbfa f_\mbfc, f_\mbfb f_\mbfe)}T_\mbfb T_\mbfe\\
        &= \Sylv(E_{\mbfa,\mbfb},E_{\mbfc,\mbfe}).
    \end{align*} The second equality is given by the decomposition of $\mathbf{u}$ and $\mathbf{v}$ into subsequences $\mathbf{a}$, $\mbfb$, $\mbfc$, and $\mbfe$. To see the last equality, we apply \cref{prop:MonDecomp} to $(f_\mbfa f_\mbfc, f_\mbfb f_\mbfe)$. 

    Notice that our choice of subsequences was arbitrary. In particular, letting $\ell = 1$, one may construct all the equations belonging to $\Lambda$ recursively. This concludes our proof.
\end{proof}

It now follows from the proof of \cref{thm:SylvFormMainThm} that $\Lambda$ is closed under taking Sylvester forms proving \cref{item:Sylv3} of \cref{rem:Lambda}. Moreover, all reduced Koszul relations are Sylvester forms. As a consequence of \cref{thm:SylvFormMainThm}, we now present an algorithm that describes the defining ideal of $\mcR(I)$ of a monomial ideal $I$.

\begin{algo}\label[algo]{algo:GenSet}
    Let $I = (f_1,\dots,f_n)$ be a monomial ideal in $R$. 
    \begin{enumerate}
        \item \textit{Constructing the linear equations}: These are given by the reduced Koszul relations $E_{a_1,b_1}$. 
        \item \textit{Constructing the quadratic equations}: Take the Sylvester form of all possible pairs of linear equations $E_{a_1,b_1}$ and $E_{a_2,b_2}$ previously constructed.
        \item \textit{Constructing the cubic equations}: Take the Sylvester form of all possible pairs of quadratic equations previously constructed and linear equations constructed.
        \item \textit{Constructing the degree $t$ equations}: Take the Sylvester form of all possible pairs of degree $t-1$ equations previously constructed and linear equations constructed.
        \item \textit{Constructing largest degree equation}: Terminate once the relation-type of $I$ has been reached.
    \end{enumerate}
\end{algo}

\begin{remark}
    A shortcoming of the algorithm is that it is still a \textit{brute-force} method of producing equations, therefore, yielding many redundancies. However, being able to construct equations degree-by-degree provides additional structure to the defining ideal $\mcJ$ that was otherwise unknown. 
\end{remark}
    
In \cref{sec:MonACI}, we demonstrate how \cref{algo:GenSet} can be refined to produce a minimal generating set of $\mcJ$ when the ideal $I$ is given more structure. For instance, see \cref{ex:MonACI}.

We now provide another necessary condition that is much stronger than \cref{prop:SylvCD} and again, this condition can be checked directly.

\begin{cor}\label[cor]{cor:SylvCD}
    Let $E_{\mathbf{u},\mathbf{v}}$ be a degree $t$ equation in $\Lambda$. Then $E_{\mathbf{u},\mathbf{v}}$ is nonminimal if there exists some subsequences $\mbfa = (u_1,\dots, u_\ell)$, $\mbfb = (v_1,\dots, v_\ell)$, $\mbfc = (u_{\ell+1},\dots, u_t)$, and $\mbfe = (v_{\ell+1},\dots, v_t)$ such that 
    \[
    C = \left(\frac{f_\mbfb}{(f_\mbfa,f_\mbfb)},\frac{f_\mbfc}{(f_{\mbfc},f_{\mbfe})}\right)=1\quad \text{or}\quad D = \left(\frac{f_\mbfa}{(f_{\mbfa},f_\mbfb)},\frac{f_\mbfe}{(f_\mbfc,f_\mbfe)}\right)=1.
    \]
\end{cor}
\begin{proof}
    Because we can now realize $E_{\mathbf{u},\mathbf{v}}$ as the Sylvester form $\Sylv(E_{\mbfa,\mbfb},E_{\mbfc,\mbfe})$, the claim follows directly from \cref{prop:SylvCD}.
\end{proof}
\begin{remark}
    From \cref{obs:decomp}, one can apply \cref{cor:SylvCD} and the proof of \cref{thm:SylvFormMainThm} to any subsequences $\mbfa$, $\mbfb$ of $\mathbf{u}$, $\mathbf{v}$, not necessarily the subsequences defined by the first $\ell$ elements.
\end{remark}

The next example suggests that monomial ideals with additional structure, in this case the property being $\mfM-$primary, have defining ideals that also exhibit additional structure.

\begin{example}\label[example]{ex:MonACI}
    Let $R = \kk[x_1,x_2,x_3]$ and consider the ideal $I$ generated by \[
    f_1 = x_1^3, \quad f_2 = x_2^3,\quad f_3 = x_3^3, \quad f_4 = x_1x_2x_3.
    \] Let $\Phi = R[T_1,T_2,T_3,W]\rightarrow \mcR(I)$ be the map given by $T_i \mapsto f_it$ and $W \mapsto f_4t$. A minimal generating set for the defining ideal $\mcJ$ can be computed with Macaulay2 \cite{M2}:
    \begin{center}
    \begin{tikzpicture}[squarenode/.style={rectangle, draw=gray!60, fill=gray!5, very thick, minimum size=7mm}]
        \node[squarenode] (L1) {$x_1^2W-x_2x_3T_1$};
        \node[squarenode] (L2) [below=.25cm of L1]{$x_2^2W-x_1x_3T_2$};
        \node[squarenode] (L3) [below=.25cm of L2]{$x_3^2W-x_1x_2T_3$};
        \node[squarenode] (K1) [below=.25cm of L3]{$x_1^3T_2-x_2^3T_1$};
        \node[squarenode] (K2) [below=.25cm of K1]{$x_1^3T_3-x_3^3T_1$};
        \node[squarenode] (K3) [below=.25cm of K2]{$x_2^3T_3-x_3^3T_2$};
        \node[squarenode] (Q1) [right=2.2cm of L2]{$x_1x_2W^2-x_3^2T_1T_2$};
        \node[squarenode] (Q2) [right=2.2cm of L3]{$x_1x_3W^2-x_2^2T_1T_3$};
        \node[squarenode] (Q3) [below=.25cm of Q2]{$x_2x_3W^2-x_1^2T_2T_3$};
        \node[squarenode] (C) [right=2.2cm of Q1]{$W^3-T_1T_2T_3$};
        \node (Lin) [above=1.25cm of L2]{Linear Equations};
        \node (Quad) [above=1.25cm of Q1]{Quadratic Equations};
        \node (Quad) [above=1.25cm of C]{Cubic Equation};

        \draw[->, line width = .25mm, red] (L1.east) -- (Q1.north west);
        \draw[->, line width = .25mm, red] (L2.east) -- (Q1.west);
        \draw[->, line width = .25mm, red] (L1.east) -- (C.north west);
        \draw[->, line width = .25mm, red] (Q1.east) -- (C.west);
        \draw[->, line width = .25mm, red] (L1.east) -- (Q2.north west);
        \draw[->, line width = .25mm, red] (L2.east) -- (Q3.north west);
        \draw[->, line width = .25mm, red] (L3.east) -- (Q3.west);
        \draw[->, line width = .25mm, red] (L3.east) -- (Q2.west);
    \end{tikzpicture}
    \end{center}
    Each of the nonlinear equations has two red arrows directed to it. These indicate that the equation arises as the Sylvester form of the two equations that are directed to it. For example, the quadratic equation $Q = x_1x_2W^2-x_3^2T_1T_2$ has two red arrows coming from the linear equations $L_1 = x_1^2W-x_2x_3T_1$ and $L_2 = x_2^2W-x_1x_3T_2$. This is because $Q$ can be realized as $\Sylv(L_1,L_2)$. Similarly, the cubic equation $C = W^3 - T_1^2T_2$ arises (nonuniquely) as the Sylvester form of $Q$ and $L_1$.  
\end{example}
\begin{remark}\label[remark]{rem:Converse}
    For $I$ as in \cref{ex:MonACI}, the equation \[E = \Sylv(x_2x_3W^2-x_1^2T_2T_3\,,\,x_1^3T_3-x_3^3T_1) =x_1x_2W^2T_3- x_3^2T_1T_2T_3\] is a nonminimal equation in $\mcJ$, which arises as the Sylvester form of two minimal equations with $C$ and $D$ not equal to $1$. Thus, the converse of \cref{prop:SylvCD} does not hold in general. 
\end{remark}

\begin{section}{Applications to Special Families}\label{sec:MonACI}

In this section, we apply our approach of Sylvester forms to study the Rees algebra of some special families of monomial ideals. In particular, we investigate the problem of bounding the relation-type and the problem of determining the defining equations. We provide a bound on the relation-type of a square-free Veronese ideal in \cref{thm:SqF} and an optimal algorithm that produces a minimal generating set for any $\mfM-$primary monomial almost complete intersection in \cref{algo:MonACI}.

\subsection{Linearly presented ideals}
Recall that an ideal $I$ is \textbf{linearly presented} if it is presented by a matrix $\varphi$ with linear entries in $R$. Optimal bounds for the relation-type of such ideals is known in a limited number of cases, and much less is understood about their defining ideals. 

We consider \textbf{square-free Veronese} ideals, that is, the ideals $I_{d,k}$ that are generated by all square-free monomials of degree $k$ in $R$. This class of ideals is known to be of fiber-type by a theorem of \cite{HHV} and several invariants such as Castelnuovo-Mumford regularity and depth of powers $I_{n,d}^k$ have been determined, for instance, see \cite{Raicu,HHBook}. In this subsection, we show that the relation type of the ideals $I_{d,k}$ is at most two, recovering a result of \cite{CDG} by using Sylvester forms.

We begin by proving \cref{prop:FiberType} which allows us to decompose a fiber equation into the Sylvester form of two equations with comparable $R-$coefficients. This statement holds more generally, in the setting of an arbitrary monomial ideal, not only for square-free Veronese ideals.

\begin{prop}\label[prop]{prop:FiberType}
    Let $E_{\mathbf{u},\mathbf{v}}$ be a degree $t$ fiber equation in $\Lambda$. Then for any subsequences $\mbfa = (u_1,\dots, u_\ell)$, $\mbfc = (u_{\ell+1},\dots, u_t)$ of $\mathbf{u}$ and $\mbfb = (v_1,\dots, v_\ell)$, $\mbfe = (v_{\ell+1},\dots, v_t)$ of $\mathbf{v}$, we have that
    \[
    \frac{f_\mbfb}{(f_\mbfa,f_\mbfb)} = \frac{f_\mbfc}{(f_\mbfc,f_\mbfe)} \quad \text{ and }\quad \frac{f_\mbfa}{(f_\mbfa,f_\mbfb)}=\frac{f_\mbfe}{(f_\mbfc,f_\mbfe)}.
    \]
\end{prop}
\begin{proof}
    Since $E_{\mathbf{u},\mathbf{v}}$ may be realized as the Sylvester form \[\Sylv:=\Sylv(E_{\mbfa,\mbfb},E_{\mbfc,\mbfe}) = \frac{f_{\mbfb} f_\mbfe}{(f_\mbfa f_\mbfc,f_\mbfb f_\mbfe)}T_\mbfa T_\mbfc-\frac{f_\mbfa f_\mbfc}{(f_\mbfa f_\mbfc, f_\mbfb f_\mbfe)}T_\mbfb T_\mbfe,\] it follows that the $R-$coefficients of $\Sylv$ are degree zero monomials. Therefore, after decomposing the monomial $(f_\mbfa f_\mbfc, f_\mbfb f_\mbfe)$ by using \cref{prop:MonDecomp}, we have that \[\frac{f_\mbfb}{(f_\mbfa,f_\mbfb)\left(\frac{f_\mbfb}{(f_\mbfa,f_\mbfb)},\frac{f_\mbfc}{(f_\mbfc,f_\mbfe)}\right)} \quad \text{and }\quad \frac{f_\mbfe}{(f_\mbfc,f_\mbfe)\left(\frac{f_\mbfa}{(f_\mbfa,f_\mbfb)},\frac{f_\mbfe}{(f_\mbfc,f_\mbfe)}\right)}\] are also degree zero monomials since their product is a degree zero monomial. Moreover, \[
    \frac{f_\mbfb}{(f_\mbfa,f_\mbfb)} = \left(\frac{f_\mbfb}{(f_\mbfa,f_\mbfb)},\frac{f_\mbfc}{(f_\mbfc,f_\mbfe)}\right) \quad \text{and} \quad \frac{f_\mbfe}{(f_\mbfc,f_\mbfe)} = \left(\frac{f_\mbfa}{(f_\mbfa,f_\mbfb)},\frac{f_\mbfe}{(f_\mbfc,f_\mbfe)}\right). 
    \] An identical argument shows that \[
    \frac{f_\mbfc}{(f_\mbfc,f_\mbfe)} = \left(\frac{f_\mbfb}{(f_\mbfa,f_\mbfb)},\frac{f_\mbfc}{(f_\mbfc,f_\mbfe)}\right) \quad \text{and} \quad \frac{f_\mbfa}{(f_\mbfa,f_\mbfb)} = \left(\frac{f_\mbfa}{(f_\mbfa,f_\mbfb)},\frac{f_\mbfe}{(f_\mbfc,f_\mbfe)}\right),
    \] completing the proof of the claim.
\end{proof}

The following lemma will allow us to prove \cref{thm:SqF} inductively. Here we let $m_i,n_i$ denote degree one monomials in $R$.

\begin{lemma}\label[lemma]{lem:SqF}
    Let $I_{d,k}$ be a square-free Veronese ideal and $E_{\mbfa,\mbfb} = m_1\dots m_q T_\mbfa-n_1\dots n_q T_\mbfb$ be an equation in $\Lambda$. Then there exists linear equations \[
    L_1 = m_1T_{a_\ell}-n_1T_{c} \quad \text{or}\quad L_2 = m_1T_s-n_1T_{b_\ell}
    \] in $\Lambda$. Moreover, we may assume $\ell = 1$ and write $E_{\mbfa,\mbfb}$ as the linear combination
    \begin{gather*}
      m_2\dots m_qT_{a_2}\dots T_{a_t}(m_1T_{a_1}-n_1T_c)-n_1(m_2\dots m_qT_cT_{a_2}\dots T_{a_t}-n_2\dots n_q T_{b_1}\dots T_{b_t})\\
      \text{or}\\
      m_1(m_2\dots m_qT_{a_1}\dots T_{a_t}-n_2\dots n_qT_sT_{b_2}\dots T_{b_t})-n_2\dots n_qT_{b_2}\dots T_{b_t}(m_1T_{s}-n_1T_{b_1}).
    \end{gather*}
\end{lemma}
\begin{proof}
    It is enough, in fact equivalent, to show that for some $\ell$, \[\frac{m_1f_{a_\ell}}{n_1} \quad \text{or}\quad  \frac{n_1 f_{b_\ell}}{m_1} \quad \text{belong to }I_{d,k}.
    \] Suppose that $\frac{n_1f_{b_\ell}}{m_1}$ is not an element of $I_{d,k}$ for all $\ell$. It follows that $\deg_{n_1}f_{b_\ell}\geq \deg_{m_1}f_{b_\ell}$ for all $\ell$. In particular, \[
    \deg_{n_1}f_{\mbfa}> \deg_{n_1} f_{\mbfb} \geq \deg_{m_1}f_{\mbfb} > \deg_{m_1}f_{\mbfa}.
    \] Thus there exists some $\ell$ such that $\deg_{n_1}f_{a_{\ell}}>\deg_{m_1}f_{a_\ell}$ proving that $\frac{m_1f_{a_\ell}}{n_1}$ is an element of $I_{d,k}$.
\end{proof}
\begin{remark}
   \cref{lem:SqF} holds for any pair $m_i$ and $n_j$. Whenever $E_{\mbfa,\mbfb}$ is a linear equation, the proof of \cref{lem:SqF} shows that both $L_1$ and $L_2$ are equations in $\Lambda$. Additionally, one can use \cref{lem:SqF} to prove the fiber-typeness of $I_{d,k}$.
\end{remark}

\begin{thm}\label{thm:SqF}
    The Rees algebra $\mcR(I_{d,k})$ is defined by equations of degree at most two.
\end{thm}
\begin{proof}
    Because $I_{d,k}$ is of fiber-type, it suffices to consider a fiber equation $E_{\mbfa,\mbfb}$ of degree $t$ greater than two and show that it is nonminimal.
    
    From \cref{prop:FiberType}, it follows that $E_{\mbfa,\mbfb}$ may be realized as the Sylvester form of the two equations 
    \begin{align*}
        G = m_1\dots m_q &T_{a_1}-n_1\dots n_q T_{b_1},\quad \text{and}\\
        H = n_1\dots n_q T_{a_2}\dots &T_{a_t}- m_1\dots m_q T_{b_2}\dots T_{b_t}.
    \end{align*} Here $m_i,n_i$ denote degree one monomials in $R$. We may assume that $L_1 = n_1T_{a_2}-m_1T_c$ is a linear equation in $\Lambda$ by \cref{lem:SqF}. Moreover, $H$ may be written as 
    \[
    n_2\dots n_q T_{a_3}\dots T_{a_t}(\underbrace{n_1T_{a_2}-m_1T_{c}}_{L_1}) + m_1(\underbrace{n_2\dots n_qT_cT_{a_3}\dots T_{a_t}-m_2\dots m_qT_{b_2}\dots T_{b_t}}_{W_1}).
    \] 
    If $q$ were 1, then $\Sylv(G,L) = T_{a_1}T_{a_2}-T_{b_1}T_c$ and $E_{\mbfa,\mbfb}$ would be nonminimal. Therefore, we may suppose that $q> 1$.

    Notice that by \cref{lem:SqF}, we may assume that $L_2 = m_1T_{a_1}-n_1T_e$ is a linear equation in $\Lambda$ and write $G$ as \[
    m_2\dots m_q(\underbrace{m_1T_{a_1}-n_1T_e}_{L_2})+n_1(\underbrace{m_2\dots m_q T_e-n_2\dots n_q T_{b_1}}_{W_2}).
    \] Moreover, $E_{\mbfa,\mbfb} = T_{a_3}\dots T_{a_t}\cdot\Sylv(L_1,L_2) + \Sylv(W_1,W_2)$. Observe that the $R-$coefficients of $W_1$ and $W_2$ have degree $q-1$, hence $\Sylv(W_1,W_2)$ is nonminimal by induction on $q$. Furthermore, $E_{\mbfa,\mbfb}$ is nonminimal as desired.
\end{proof}

\subsection{$\mfM-$primary almost complete intersections}
Let $\mfM = (x_1,\dots,x_d)$ denote the unique homogeneous maximal ideal of $R$. Let $I$ be an $\mfM-$primary monomial almost complete intersection. Then $I$ is necessarily of the form  \[I = (x_1^{h_1},x_2^{h_2},\dots,x_d^{h_d},x_1^{b_1}x_2^{b_2}\dots x_d^{b_d}), \quad h_i>b_i\geq 0.\] Let $B = R[T_1,\dots,T_d,W]$ be a standard graded polynomial ring. Throughout, we will consider the map $\Phi: B \twoheadrightarrow \mcR(I) \subset R[t]$ given by $T_i \mapsto x_i^{h_i}t$ and $W \mapsto x_1^{b_1}x_2^{b_2}\dots x_d^{b_d}t$. In the discussion that follows, it will become apparent why we label the variable in $B$ mapping under $\Phi$ to the non-pure power of $I$ as $W$. In particular, see \cref{prop:Struct}.

Our main contribution in this section is \cref{algo:MonACI} where we describe a step-by-step procedure to explicitly describe a minimal generating set of $\mcJ$, the defining ideal of the Rees algebra of any $\mfM-$primary monomial almost complete intersection. As mentioned in the introduction, descriptions of the defining equations were given in special settings such as the case $d = 2$ \cite{CD} and the special class of uniform ideals in any number of variables \cite{BST}. In this sense, our results provide a complete picture of $\mcR(I)$.

Recall that complete intersections are of linear type, thus, by \cref{prop:MonACInonreduced}, we are interested in the setting where we may assume $b_1 \geq b_2 \geq \dots\geq  b_d > 0$. For the readers convenience, we state the following setup which we will assume throughout.

\begin{setup}\label[setup]{setup:MonACI}
    Let $I = (x_1^{h_1},x_2^{h_2},\dots,x_d^{h_d},x_1^{b_1}x_2^{b_2}\dots x_d^{b_d})\subset R$ such that $h_i > b_i> 0$ and $d\geq 3$. We may assume that the $b_i$'s are in decreasing order so that $b_1 \geq b_2 \geq \dots \geq b_d > 0$.
\end{setup}

\begin{notation}\label[notation]{not:MonACI} \hfill
\begin{itemize}[leftmargin=*]
    \item We define $E(a_1,\dots, a_d)$ to denote the homogeneous equation
\[
g_1W^\delta-g_2T_{1}^{a_1}\dots T_{d}^{a_d},
\] of degree $\delta = a_{1}+\dots + a_{d}$. Here we only require the $a_i$'s to be non-negative integers. Since the generators of $I$ are given explicitly, we have the $R-$coefficients \[
g_1 = \frac{x_1^{h_1a_1}\dots x_d^{h_da_d}}{\left(x_1^{h_1a_1}\dots x_d^{h_da_d},x_1^{\delta b_1}\dots x_d^{\delta b_d}\right)} \quad \text{and}\quad g_2 = \frac{x_1^{\delta b_1}\dots x_d^{\delta b_d}}{\left(x_1^{h_1a_1}\dots x_d^{h_da_d},x_1^{\delta b_1}\dots x_d^{\delta b_d}\right)}.
\] For simplicity, we will often suppress the $R-$coefficients and write them as $g_1$ and $g_2$.

\item By an abuse of notation, we will let $\mcL$ denote the set of linear equations \[
L_i = x_i^{h_i-b_i}W-\frac{x_1^{b_1}\dots x_d^{b_d}}{x_i^{b_i}}T_i \quad \text{ for } 1 \leq i \leq d
\] and the equations arising from minimal Koszul relations,
\[
K_{i,j} = x_i^{h_i}T_j-x_j^{h_j}T_i \quad \text{ for } 1 \leq i<j\leq d.
\] It is not difficult to check that, under the assumptions of \cref{setup:MonACI}, the set $\mcL$ consists of the minimal linear equations in $\Lambda$.
\item Let $\eta = \lcm\left(\frac{h_1}{(b_1,h_1)},\dots, \frac{h_d}{(b_d,h_d)}\right)$ and $\ga = \frac{b_1}{h_1}+ \dots + \frac{b_d}{h_d}$.
\end{itemize}
\end{notation}
\subsection*{Outline} The goal of this section is to provide a minimal generating set for the defining ideal of $\mcR(I)$ assuming \cref{setup:MonACI}. We begin by giving a structural result, \cref{prop:Struct}, for the defining equations from which it follows that it is enough to analyze the nonlinear equations $E(a_1,\dots,a_d)$ to achieve our goal. This is shown in \cref{prop:RecSylvMonACI}. We then present our algorithm for constructing the defining ideal and, through a series of results, we prove in \cref{thm:MonACI} that the equations given by \cref{algo:MonACI} form a minimal generating set of $\mcJ$.

\begin{prop}[Structure of defining ideal]\label[prop]{prop:Struct}
     Let $\Omega\subset \Lambda$ be the set of equations \[
     \mcL \cup\left\{E(a_1,\dots,a_d)\mid (a_1,\dots,a_d) \in \mbbZ_{\geq0}^d\right\}.
     \] Then $\Omega$ generates the defining ideal $\mcJ$. 
\end{prop}

\begin{remark}
    \cref{prop:Struct} was first proved in \cite[Proposition 2.1]{LS} by showing that $\Omega$ forms a (infinite) Gr\"obner basis of $\mcJ$ with respect to some monomial order. We provide a similar proof using Sylvester forms, which suggests that one can, more generally, obtain a similar structural result for any $\mfM$-primary monomial ideal.
\end{remark}

\begin{proof}[Proof of \cref{prop:Struct}]
    The set $\Omega$ contains the nonlinear equations in $\Lambda$ that have exactly one term divisible by some $T_i$. Since $\Lambda$ forms a generating set of $\mcJ$, it suffices to show that all nonlinear equations in $\Lambda$ with each term divisible by some $T_i$ are nonminimal.  

    Consider a nonlinear equation $E = g_1W^tT_1^{c_1}\dots T_{d}^{c_d}-g_2T_1^{a_1}\dots T_{d}^{a_d}$ in $\Lambda$. Suppose that each of the two terms is divisible by some $T_i$. Moreover, for some distinct $i$ and $j$, we have that $c_j$ and $a_i$ are strictly positive. By homogeneity, $c_1+\dots +c_d\leq a_1 +\dots +a_d$. When equality holds, the nonminimality of
    \[
    E = x_1^{h_1a_1}\dots x_d^{h_da_d}T_1^{c_1}\dots T_d^{c_d}-x_1^{h_1c_1}\dots x_d^{h_dc_d}T_1^{a_1}\dots T_d^{a_d}
    \] can easily be shown using the linear equation $x_i^{h_i}T_j-x_j^{h_j}T_i$. When equality does not hold, there exists some non-negative integers $k_1,\dots, k_d$ such that $k_i\leq a_i$ and $c_1 +\dots +c_d = k_1+\dots +k_d$.

    By \cref{thm:SylvFormMainThm}, we may then realize $E$ as the Sylvester form of the equations
    \begin{gather*}
     H = h_1W^t-h_2T_1^{a_1-k_1}\dots T_d^{a_d-k_d} \quad\text{and}\\  G = x_1^{h_1k_1}\dots x_d^{h_dk_d}T_{1}^{c_1}\dots T_{d}^{c_d}-x_1^{h_1c_1}\dots x_d^{h_dc_d}T_1^{k_1}\dots T_d^{k_d}. 
    \end{gather*} We can now analyze the $R-$coefficients to show that $h_1$ and $x_1^{h_1c_1}\dots x_d^{h_dc_d}$ are relatively prime, concluding $E = \Sylv(H,G)$ is nonminimal by \cref{prop:SylvCD}.
    
    Recall that the two terms of $E$ are relatively prime. Thus if $a_\ell$ is positive for some $\ell$, then the corresponding $c_\ell$ is zero. Furthermore, if $h_1$, the $R-$coefficient of $H$, is divisible by some $x_\ell$ then it follows that $a_\ell-k_\ell$ must be strictly positive. Therefore, $h_\ell c_\ell$ is zero and it follows that $h_1$ and $x_1^{h_1c_1}\dots x_d^{h_dc_d}$ are relatively prime as desired.
\end{proof}

Notice that in the proof of \cref{prop:Struct} it was not required to assume $b_d$ is strictly positive. Using this given structure of $\mcJ$, we show in the following proposition that our assumption that $b_d$ is strictly positive is not a restriction and can be safely assumed. 

\begin{prop}\label[prop]{prop:MonACInonreduced}
    Let $\ell = \max\{i:b_i>0\}$. If $\ell <d$ then the set of equations \[
    \mcL \cup \left\{E(a_1,\dots, a_\ell, 0, \dots, 0) \mid (a_1,\dots, a_\ell) \in \mbbZ_{\geq0}^\ell\right\}
    \] generate the defining ideal $\mcJ$.
\end{prop}
\begin{proof}
    By \cref{prop:Struct}, it suffices to show that the equation \[
    E = E(a_1,\dots, a_\ell, 1,0,\dots, 0) = g_1W^\delta-g_2T_1^{a_1}\dots T_\ell^{a_\ell}T_{\ell+1}
    \] is nonminimal. From \cref{thm:SylvFormMainThm}, we may realize the equation above as the Sylvester form of the equations 
    \begin{gather*}
        H = h_1W^{\delta-1}-h_2T_{1}^{a_1}\dots T_{\ell}^{a_\ell} \quad \text{ and }\\
        L_{\ell+1} = x_{\ell+1}^{h_{\ell+1}}W-x_1^{b_1}\dots x_\ell^{b_\ell}T_{\ell+1}.
    \end{gather*} Because $b_{\ell+1} = 0$, the $R-$coefficient $h_2$ of $H$ is not divisible by $x_{\ell+1}$. This follows from the description of $R-$coefficients given in \cref{not:MonACI}. Therefore, the equation $E$ is nonminimal by \cref{prop:SylvCD}.
\end{proof}

\begin{remark}
    In principle, one could carry out an identical analysis of the equations in $\mcJ$ for the setting of \cref{prop:MonACInonreduced} as we do here.
\end{remark}

\begin{prop}\label[prop]{prop:RecSylvMonACI}
    The nonlinear equations in $\Omega$ are obtained recursively as Sylvester forms of the linear equations $L_1,\dots, L_d$.
\end{prop}
\begin{proof}
    Let $E(a_1,\dots,a_d)$ be a nonlinear equation of degree $\delta$ in $\Omega$. Without loss of generality, suppose that $a_1$ is strictly positive. From \cref{thm:SylvFormMainThm}, it follows that \[
    E(a_1,a_2,\dots,a_d) = \Sylv(E(a_1-1,a_2,\dots,a_d)\, , \, E(1,0,\dots,0)).
    \] The claim follows by proceeding inductively on $\delta$.
\end{proof}
\begin{example}
    Returning to \cref{ex:MonACI}, we observed that for $I = (x_1^3,x_2^3,x_3^3,x_1x_2x_3)$, the nonlinear equations in our minimal generating set of $\mcJ$ were obtained by iterating Sylvester forms of the linear equations $L_1,L_2,L_3$. In particular, considering the Sylvester forms of the $L_i$ equations that were not directly reduced by \cref{prop:SylvCD}. This notion is made formal in \cref{def:ValidPair}.
\end{example}

\begin{remark}
    In the sense of \cref{prop:Struct} and \cref{prop:RecSylvMonACI}, the honest Koszul relations $K_{i,j}$ do not contribute to the nonlinear equations of $\Omega$. 
\end{remark}

\begin{definition}\label[definition]{def:ValidPair}
    A \textbf{valid pair} is a pair of equations $H = E(a_1,\dots,a_d)$ and $G = E(c_1,\dots,c_d)$ in $\Omega$ such that the factors $C$ and $D$ respective to $\Sylv(H,G)$ are not units in $R$. 
\end{definition}

We now present our algorithm that produces a minimal generating set of $\mcJ$ for any ideal $I$ that satisfies the assumptions of \cref{setup:MonACI}. Essentially, beginning with the linear equations given by $\mcL$, the algorithm takes all possible valid pairs of degree $\delta$ and degree $1$ equations to construct degree $\delta+1$ equations. We prove in \cref{thm:MonACI} that this procedure provides a minimal generating set of $\mcJ$.

\begin{algo}\label[algo]{algo:MonACI}
    Assume \cref{setup:MonACI}. 
    \begin{enumerate}
        \item\label{item:Step1} \textit{Constructing the linear equations}: These are given by the set $\mcL$ which consists of equations \[L_i \text{ for } 1 \leq i \leq d\quad \text{and}\quad K_{i,j} \text{ for } 1 \leq i<j\leq d.\]
        \item\label{item:Step2} \textit{Constructing the quadratic equations}: Take the Sylvester forms \[Q_{i,j}:=\Sylv(L_i,L_j),\quad  \text{for all } 1 \leq i < j \leq d.\]
        \item\label{item:Step3} \textit{Constructing the cubic equations}: Take the Sylvester forms of valid pairs of $Q_{i,j}$ previously constructed and $L_k$ for $1\leq k\leq d$.
        \item\label{item:Step4} \textit{Constructing the degree $\delta+1$ equations}: Take Sylvester forms of valid pairs of degree $\delta$ equations $E(a_1,\dots, a_d)$ previously constructed and $L_k$ for $1 \leq k \leq d$ producing the equation \[
        E(a_1,\dots,a_{k-1}, a_k+1,a_{k+1}\dots, a_d).
        \] 
        \item\label{item:Step5} \textit{Constructing largest degree equation}: Proceed until an equations \[\mcF_1 = W^t-g_2T_1^{a_1}\dots T_d^{a_d} \, \text{ or } \, \mcF_2 = g_1W^t-T_1^{a_1}\dots T_d^{a_d}\, \text{ or }\, \mcF = W^t-T_1^{a_1}\dots T_d^{a_d}\] are constructed. 
        \item\label{item:Step6} \textit{Pruning}: Letting $\Theta$ denote the set of all equations previously constructed, discard the equation \[E(a_1,\dots,a_d) = g_1W^t-g_2T_1^{a_1}\dots T_d^{a_d}\] in $\Theta$, if there exists a different equation \[
        E(c_1,\dots,c_d) = f_1W^\delta-f_2T_1^{c_1}\dots T_d^{c_d}
        \] in $\Theta$ such that $f_1W^\delta$ divides $g_1W^t$. This can be done degree-by-degree.
    \end{enumerate}
\end{algo}

\begin{thm}[Minimal generating set of defining ideal]\label{thm:MonACI}
    Assume \cref{setup:MonACI}. A minimal generating set for the defining ideal of $\mcR(I)$ is given by \cref{algo:MonACI}.
\end{thm}

Let $\Gamma$ denote the final set of equations given by \cref{algo:MonACI}. Before we can show that $\Gamma$ is a minimal generating set of $\mcJ$, we prove three necessary lemmas. In particular, it is not clear beforehand whether only taking Sylvester forms of valid pairs as in \cref{algo:MonACI} will produce a generating set of $\mcJ$. That is now shown in the following lemma:

\begin{lemma}\label[lemma]{lem:NotValidPairs}
    Let $E(a_1, \dots, a_d)$ be an equation in $\Omega$ and $\Delta = \{i_1<\dots<i_c\}$ such that for each $i_\ell \in \Delta$, the pairs $E$ and $L_{i_\ell}$ are not valid pairs. Then the equation \[
    H=E(a_1,\dots, a_{i_1}+k_1,\dots, a_{i_c}+k_c,\dots,a_d), \quad \text{ for}\quad k_\ell\geq0
    \] and some $k_\ell>0$, is nonminimal. 
\end{lemma}
\begin{proof}
    Let $G$ denote the equation $E(0,\dots, k_1, \dots, k_c, \dots, 0)$ and $E$ the equation $E(a_1, \dots, a_d)$ such that we may realize $H$ as the Sylvester form $\Sylv(E,G)$. Let $\mathbf{k} = k_1+\dots+k_c$. Then the equations $E$ and $G$ may then be written as
    \begin{gather*}
       E = g_1W^\delta-g_2T_1^{a_1}\dots T_{d}^{a_d} \quad \text{ and }\\
       G = h_1 W^{\mathbf{k}}- h_2T_{i_1}^{k_1}\dots T_{i_c}^{k_c}.
    \end{gather*} We shall show that under the conditions of the claim, we may apply \cref{prop:SylvCD} directly to show that $\Sylv(E,G) = H$ is nonminimal as desired.

    By assumption, the pairs $E,L_{i_\ell}$ are not valid pairs. That is, the factors $C$ or $D$ with respect to $\Sylv(E,L_{i_\ell})$ are units in $R$. We show that if $C$ is a unit for some $\Sylv(E,L_{i_j})$, then it must be that $D$ is a unit for each $\Sylv(E,L_{i_\ell})$. A simple argument then shows that, under these conditions, $g_2$ and $h_1$ are relatively prime, or equivalently, $D$ is a unit for $\Sylv(E,G)$.
    
    Suppose that $C$ is a unit for some $\Sylv(E,L_{i_j})$. Therefore, given the description of the $R-$coefficients in \cref{not:MonACI}, it follows that \[
    g_1 = x_{i_j}^{h_{i_j}a_{i_j}-\min\{h_{i_j}a_{i_j},\delta b_{i_j}\}}.
    \] In the case where $h_{i_j}a_{i_j} = \min\{h_{i_j}a_{i_j},\delta b_{i_j}\}$, the claim follows directly by \cref{prop:SylvCD} because $g_1$ is a unit. Thus, we may assume that $h_{i_j}a_{i_j}>\delta b_{i_j}$ and it then follows that both factors $C$ and $D$ are units for the Sylvester form $\Sylv(E,L_{i_j})$. Moreover, because $C$ or $D$ must be a unit for each $\Sylv(E,L_{i_\ell})$ and the above argument shows that $C$ can only be a unit for at most one Sylvester form $\Sylv(E,L_{i_\ell})$, we may assume, additionally, that the factor $D$ must be a unit for each $\Sylv(E,L_{i_\ell})$.

    Finally, we show that $g_2$ and $h_1$ are indeed relatively prime completing the proof of the claim. First, observe that because $D$ is a unit for each $\Sylv(E,L_{i_\ell})$, each pair $g_2, x_{i_\ell}$ is relatively prime. The $R-$coefficient $h_1$ may be written as \[
    h_1 = x_{i_1}^{h_{i_1}k_1-\min\{h_{i_1}k_1,\mathbf{k}b_{i_1}\}}\dots x_{i_c}^{h_{i_c}k_c-\min\{h_{i_c}k_c,\mathbf{k}b_{i_c}\}}
    \] and it follows that $g_2$ and $h_1$ are relatively prime hence by \cref{prop:SylvCD}, the equation $H$ is nonminimal.
\end{proof}
\begin{remark}
    \cref{prop:SylvCD} implies \cref{lem:NotValidPairs} in the case where $\Delta = \{i_1\}$ and $k_1 = 1$. Hence, \cref{lem:NotValidPairs} may be viewed as an iterated application of \cref{prop:SylvCD} in the setting of \cref{setup:MonACI}. 
\end{remark}

In \cref{algo:MonACI}, the equations that were not constructed were equations that were not valid pairs. In the given procedure, the equations that were not constructed could not contribute later to produce higher-degree equations. In \cref{lem:NotValidPairs}, we essentially show if we do not explicitly terminate the algorithm at \cref{item:Step5}, then \crefrange{item:Step1}{item:Step4} will produce a generating set of $\mcJ$.

The next lemma shows that if \cref{algo:MonACI} produced a finite generating set in \crefrange{item:Step1}{item:Step5}, then proceeding with \cref{item:Step6} will produce a minimal generating set.

\begin{lemma}\label[lemma]{lem:MonExp}
    Let $E = E(a_1,\dots,a_d)$ be an equation in $\Omega$ written as $g_1W^\delta-g_2T_{1}^{a_1}\dots T_d^{a_d}$. Then $E$ is minimal if and only if there does not exist a different equation $G = E(c_1,\dots, c_d)$ in $\Omega$ written as $f_1W^t-f_2T_1^{c_1}\dots T_d^{c_d}$ such that $f_1W^t$ divides $g_1W^\delta$. 
\end{lemma}
\begin{proof}
    Suppose that $E$ is minimal and there exists such a $G$ in $\Omega$. Then we may write $E$ as \[
    E = \frac{g_1W^\delta}{f_1W^t}(G)+\underbrace{\frac{g_1W^\delta}{f_1W^t}f_2T_1^{c_1}\dots T_d^{c_d}-g_2T_1^{a_1}\dots T_d^{a_d}}_{W}.
    \] It follows from the proof of \cref{prop:Struct} that $W$ is nonminimal and hence $E$ is nonminimal.
    
    For the converse, suppose that $E$ is nonminimal. Since it is shown in \cref{prop:Struct} that $\Omega$ is a generating set of $\mcJ$, then $E$ may be written as the linear combination \[
    E = \alpha_1E_1 + \dots +\alpha_kE_k, \quad \text{ such that } 0\neq \alpha_i \in B\,,\, E_i \in \Omega. 
    \] By homogeneity, we may assume that $\deg(\al_iE_i) = \deg(E) = \delta$. In particular, there is a unique monomial expansion of $\al_1E_1 + \dots +\al_kE_k$ such that each term of the expansion is divisible by a term of some $E_i$. Because $g_1W^\delta$ is necessarily divisible by a term in this monomial expansion, it follows that $g_1W^t$ is divisible by a term of some $E_i$. 

    Recall that the equations of $\Omega$ are of two forms: $E(c_1,\dots,c_d)$ or $K_{i,j}$. The terms of $K_{i,j}$ clearly do not divide $g_1W^t$, therefore there must exist an equation \[G = E(c_1,\dots,c_d) = f_1W^t-f_2T_1^{c_1}\dots T_d^{c_d}\] such that $f_1W^t$ divides $g_1W^\delta$. 
\end{proof}

Recall that $\eta$ and $\ga$ were defined in \cref{not:MonACI}.

\begin{lemma}\label[lemma]{lem:TypeOfFE}
    Assume \cref{setup:MonACI}. Then the following hold:
    \begin{enumerate}
        \item\label{item:eq1} $W^\delta-g_2T_1^{a_1}\dots T_d^{a_d}$ belongs to $\Omega$ if and only if $\ga>1$.
        \item\label{item:eq2} $W^\delta-T_1^{a_1}\dots T_d^{a_d}$ belongs to $\Omega$ if and only if $\ga = 1$.
        \item\label{item:eq3} $g_1W^\delta - T_1^{a_1}\dots T_d^{a_d}$ belongs to $\Omega$ if and only if $\ga < 1$.
    \end{enumerate}
\end{lemma}
\begin{proof}
    A homogeneous equation $E = f_1W^{\delta}-f_2T_1^{a_1}\dots T_d^{a_d}$ belongs to $\Omega$ if and only if 
    \begin{align}\label{eq}
        \Phi(f_1)x_1^{\delta b_1}\dots x_d^{\delta b_d} = \Phi(f_2)x_1^{h_1a_1}\dots x_d^{h_d a_d}.
    \end{align} We show that the statement of \cref{item:eq3} holds and claim that \cref{item:eq1,item:eq2} follow through a similar argument.

    Suppose that $g_1W^\de-T_1^{a_1}\dots T_d^{a_d}$ belongs to $\Omega$. From \cref{eq}, it follows that $\de b_i \leq h_i a_i$ for each $i$. Assuming that $g_1$ is not a unit in $R$, there exists some $i$ such that $\de b_i< h_i a_i$. Therefore,
    \[
    \delta \ga = \frac{\de b_1}{h_1}+\dots + \frac{\de b_d}{h_d} < a_1 + \dots + a_d = \delta
    \] and hence $\ga < 1$. 
    
    Next, we suppose that $\ga < 1$ and construct an equation in $\Omega$ of the desired form. For $1\leq i \leq d$, let $a_i = \frac{\eta b_i}{h_i}$ and consider the equation $\mcF = W^\eta - T_1^{a_1}\dots T_d^{a_d}$ in $B$. It is not difficult to check that \[ 
    \Phi(W^\eta) = x_1^{\eta b_1} \dots x_d^{\eta b_d}t^\eta \quad \text{ and }  \quad \Phi(T_1^{a_1}\dots T_d^{a_d} )= x_1^{\eta b_1}\dots x_d^{\eta b_d}t^{\eta \gamma},
    \] however, if $\ga \neq 1$, then clearly $\mcF$ is not homogeneous. Indeed since $\ga<1$, the degree of the term $W^\eta$ of $\mcF$ is strictly larger than the degree of $T_1^{a_1}\dots T_d^{a_d}$. Nevertheless, from $\mcF$ we construct the homogeneous equation \[
    \mcF_2 = x_1^{(\eta-\eta \ga)b_1}\dots x_d^{(\eta-\eta\ga)b_d}W^{\eta - (\eta-\eta \ga)} - T_1^{a_1}\dots T_{d}^{a_d}.
    \] Notice that $\mcF_2 = E(a_1,\dots,a_d)$ which belongs to $\Omega$, concluding the statement of \cref{item:eq3}.
\end{proof}

\begin{prop}[Relation type of $I$]\label[prop]{prop:RelType}
    Assume \cref{setup:MonACI}. Then $\reltype(I) \leq \eta$.
\end{prop}
\begin{proof}
    We show that if an equation \[\mcF_1 = W^\delta - g_2T_1^{a_1}\dots T_d^{a_d} \quad \text{ or }\quad \mcF_2 =g_1W^\delta - T_1^{a_1}\dots T_d^{a_d} \] belongs to $\Omega$, then $\reltype(I) \leq \delta$. Once that is shown, the existence of an equation $\mcF_1$ or $\mcF_2$ in $\Omega$ of degree less than or equal to $\eta$ is shown in \cref{lem:TypeOfFE}. Thus the claim follows.

    Suppose that an equation of the form $\mcF_1$ belongs to $\Omega$. It follows from \cref{lem:MonExp} that any equation in $\Omega$, say \[
    E(c_1,\dots,c_d) = f_1W^t-f_2T_1^{c_1}\dots T_{d}^{c_d},
    \] of degree $t \geq \delta$ and different from $\mcF_1$, is nonminimal since $W^\delta$ divides $f_1W^t$.
    
    Now suppose that an equation of the form $\mcF_2$ belongs to $\Omega$ and consider an equation \[
    G = E(c_1,\dots,c_d) = f_1W^t-f_2T_1^{c_1}\dots T_d^{c_d}
    \] in $\Omega$ of degree $t\geq \delta$ and different from $\mcF_2$. We shall show that $G$ is nonminimal using Sylvester forms and the criterion of \cref{prop:SylvCD}. Notice that if $c_i \geq a_i$ for each $i$, then we may realize $G$ as the Sylvester form of \[
    \mcF_2  = g_1W^\delta-T_1^{a_1}\dots T_d^{a_d} \quad \text{ and }\quad H = h_1 W^{t-\delta}-h_2T_1^{c_1-a_2}\dots T_d^{c_d-a_d}.
    \] Since $G$ and $\mcF_2$ are different, there must exist some $c_i>a_i$ and thus such an $H$ as above exists in $\Omega$. Moreover, the factors $D$ with respect to $\Sylv(\mcF_2,H)$ is a unit and hence $G$ is nonminimal by \cref{prop:SylvCD}.
    
    Letting $e_i = \min\{a_i,c_i\}$ and $\mbfe = e_1+\dots +e_d$, we may now assume that $a_i > e_i$ for some $i$. Furthermore, we may realize $\mcF_2$ as the Sylvester form of equations \[
    h_1W^{\mbfe}-h_2T_1^{e_1}\dots T_d^{e_d} \quad \text{ and }\quad k_1W^{\delta-\mbfe}-k_2T_1^{a_1-e_1}\dots T_d^{a_d-e_d}.
    \] Similarly, we may realize $G$ as the Sylvester form of equations \[
    h_1W^{\mbfe}-h_2T_1^{e_1}\dots T_d^{e_d} \quad \text{ and }\quad r_1W^{t-\mbfe}-r_2T_1^{c_1-e_1}\dots T_d^{c_d-e_d}.
    \] With this decomposition, we will show that $G$ is nonminimal by showing that $h_2$ and $r_1$ are relatively prime and hence directly applying \cref{prop:SylvCD}.

    From \cref{prop:FiberType} and examining the $R-$coefficients of the equations above, it follows that $h_2k_2 = (h_1,k_2)(h_2,k_1)$ and therefore $h_2$ divides $k_1$. By construction, $k_1$ and $r_1$ are relatively prime since $T_1^{a_1-e_1}\dots T_d^{a_d-e_d}$ and $T_1^{c_1-e_1}\dots T_d^{c_d-e_d}$ are relatively prime. Hence, $h_2$ and $r_1$ must be relatively prime as desired.
    
    We have shown that if there is an equation $\mcF_1$ or $\mcF_2$ in $\Omega$, the relation type of $I$ is bounded above by $\delta$, the degree of $\mcF_1$ or $\mcF_2$. The existence of such equations is given by \cref{lem:TypeOfFE} and therefore we obtain the desired bound.
\end{proof}
\begin{remark}
    The bound $\reltype(I)\leq \eta$ is, in fact, optimal in the sense that there exist ideals whose relation type achieves this bound. This is shown in \cref{prop:RelTypeMonACI}.
\end{remark}

We are now ready to prove the main result of this section.

\begin{proof}[Proof of \cref{thm:MonACI}]
    Let $\Theta$ denote the set of equations given by \cref{item:Step1,item:Step2,item:Step3,item:Step4,item:Step5} of \cref{algo:MonACI}. The iterative procedure of \crefrange{item:Step1}{item:Step4} only constructs Sylvester forms of \textit{valid pairs}. Combining \cref{lem:NotValidPairs}, \cref{lem:TypeOfFE}, and \cref{prop:RelType}, we have that repeating the Sylvester forms of valid pairs procedure and forcefully terminating at the relation type, produces a finite generating set $\Theta$ of the defining ideal of $\mcR(I)$. Finally, \cref{lem:MonExp} shows that the degree-by-degree pruning done in \cref{item:Step6} will produce a minimal generating set.
\end{proof}

We conclude this section with a brief discussion on the equigenerated setting. As an application of \cref{algo:MonACI}, we provide the precise relation type of $I$ and in a special case, an explicit closed formula for $\mcJ$.

\begin{setup}\label[setup]{setup:MonACIEqui}
    Assume \cref{setup:MonACI}. Additionally, assume that $I$ is equigenerated in degree $h$.
\end{setup}

\begin{prop}\label[prop]{prop:RelTypeMonACI}
    Assume \cref{setup:MonACIEqui}. Then $\reltype(I) = \eta$. 
\end{prop}
\begin{proof}
    Since $\ga = 1$, it follows from \cref{lem:TypeOfFE} that the equation in $\Gamma$ of largest degree, is the unique fiber equation $\mcF = W^\delta - T_1^{a_1}\dots T_d^{a_d}$ of degree $\delta$. By \cref{prop:RelType}, it suffices to show that $\eta \leq \delta$, or equivalently, that $\frac{h}{(b_i,h)}$ divides $\delta$ for each $i$. From \cref{eq}, it follows that for each $i$, \[
    a_i = \frac{\de b_i}{h} = \frac{\de \frac{b_i}{(b_i,h)}}{\frac{h}{(b_i,h)}}.
    \] Because $\frac{h}{(b_i,h)}$ and $\frac{b_i}{(b_i,h)}$ are relatively prime and $a_i$ is an integer, it follows that $\frac{h}{(b_i,h)}$ divides $\delta$ as desired. 
\end{proof}

\begin{thm}\label{thm:twonplusone}
    Let $I =(x_1^{2n+1},x_2^{2n+1},x_3^{2n+1},x_1^nx_2^nx_3)\subset R = \Bbbk[x_1,x_2,x_3]$ for $n\geq 1$. For $1\leq \delta \leq n$, the following set of $3n+7$ equations forms a minimal generating set of $\mcJ:$
    \begin{center}
        \begin{tikzpicture}[squarenode/.style={rectangle, draw=gray!60, fill=gray!5, very thick, minimum size=7mm}, font=\small]
        \node[squarenode] (L1) {$L_1 = x_1^{n+1}W-x_2^nx_3T_1$};
        \node[squarenode] (L2) [right=1cm of L1]{$L_2 = x_2^{n+1}W-x_1^nx_3T_2$};
        \node[squarenode] (L3) [right=1cm of L2]{$L_3 = x_3^{2n}W-x_1^nx_2^nT_3$};
        \node[squarenode] (K1) [above=.25cm of L1]{$K_{1,2} = x_1^{2n+1}T_2-x_2^{2n+1}T_1$};
        \node[squarenode] (K2) [above=.25cm of L2]{$K_{1,3} = x_1^{2n+1}T_3-x_3^{2n+1}T_1$};
        \node[squarenode] (K3) [above=.25cm of L3]{$K_{2,3} = x_2^{2n+1}T_3-x_3^{2n+1}T_2$};
        \node[squarenode] (Q1) [below=.25cm of L2]{$Q = x_1x_2W^{2}-x_3^2T_1T_2$};
        \node[squarenode] (Q2) [below left=1.25cm and -1.35cm of L2]{$E_1 = x_1^\delta x_3^{2(n-\delta)+1}W^{2\delta}-x_2^{2n-\delta+1}T_1^\delta T_2^{\delta-1}T_3$};
        \node[squarenode] (Q3) [below right=1.25cm and -1.35cm of L2]{$E_2 = x_2^\delta x_3^{2(n-\delta)+1}W^{2\delta}-x_1^{2n-\delta+1}T_1^{\delta-1}T_2^\delta T_3$};
        \node[squarenode] (C) [below=2.5cm of L2]{$E_3 = x_3^{2(n-\delta)}W^{2\delta+1}-x_1^{n-\delta}x_2^{n-\delta}T_1^\delta T_2^\delta T_3$};
        \end{tikzpicture}
    \end{center}
\end{thm}

\begin{proof}
    It suffices to show that the nonlinear equations above are produced in \cref{algo:MonACI}. Beginning with the quadratic equations, we see that the Sylvester forms of the only valid pairs are $\Sylv(L_1,L_2)$, $\Sylv(L_1,L_3)$, and $\Sylv(L_2,L_3)$. These are given by $Q$, and $E_1$, $E_2$ for $\delta = 1$, respectively. For the cubic equations, we consider valid pairs of the quadratic equations constructed and the linear equations $L_i$. Therefore, we have three Sylvester forms of valid pairs $\Sylv(Q,L_3)$, $\Sylv(E_1,L_2)$, and $\Sylv(E_2, L_1)$. Notice that these all produce the same equation, namely $E_3$ for $\delta = 1$. 
    
    Therefore, if $E_3$ is constructed for some $\delta$, then this produces two Sylvester forms of valid pairs: $E_1 = \Sylv(E_3,L_1)$ for $\delta+1$ and $E_2 = \Sylv(E_3,L_2)$ for $\delta+1$. Similarly, if $E_1$ and $E_2$ are constructed for some $\delta$, then this produces two Sylvester forms of valid pairs: $E_3 = \Sylv(E_1,L_2) = \Sylv(E_2,L_1)$ for $\delta+1$. Repeating this procedure for $1 \leq \delta \leq n$ produces all $3n+7$ equations above. Next, we argue that these $3n+7$ equations form part of a minimal generating set of $\mcJ$ concluding the result of the claim. 

    To show minimality, we argue that the procedure of \cref{item:Step6} in \cref{algo:MonACI} does not discard any of the $3n+7$ equations produced above. Because $\delta$ is between $1$ and $n$, the term $x_1^{n+1}W$ of $L_1$ cannot divide the term $x_1^{\delta}x_3^{2(n-\delta)-1}W^{2\delta}$ and similarly, the terms of $L_2$ and $L_3$ cannot divide the terms of $E_2$ and $E_3$ respectively. Therefore, it only remains to show that there is no divisibility among the $E_1$, $E_2$, and $E_3$ as in \cref{item:Step6} of \cref{algo:MonACI}. Comparing the terms \[
    x_1^\de x_3^{2(n-\de)+1}W^{2\de} \quad x_2^\de x_3^{2(n-\de)+1}W^{2\de} \quad x_3^{2(n-\de)}W^{2\de+1}
    \] of $E_1$, $E_2$, and $E_3$ respectively, it is enough to show that $E_3$ cannot reduce an equation $E_1$ or $E_2$ of larger degree.

    Suppose that $x_3^{2(n-\delta)}W^{2\de+1}$ divides $x_1^\xi x_3^{2(n-\xi)+1}W^{2\xi}$ for $x_2^{\xi}x_3^{2(n-\xi)+1}W^{2\xi}$ for some $\xi \geq \de$. Therefore $2\de+1 \leq 2\xi$ and $2(n-\de) \leq 2(n-\xi)+1$. However the second inequality is equivalent to $2\xi \leq 2\de+1$ and thus it must be that $2\de+1 = 2\xi$ which is clearly not possible. 
\end{proof}
\begin{remark}
    \cref{thm:twonplusone} illustrates that our methods developed in this section do indeed provide a practical and optimal way of describing the defining ideal $\mcJ$.
\end{remark}

\section{The multi-Rees algebra}\label{sec:MultiRees}

Let $I_1,\dots,I_r$ be ideals in $R = \Bbbk[x_1,\dots,x_d]$ and $M$ denote the $R-$module $I_1\oplus \dots \oplus I_r$. The Rees algebra $\mcR(M)$, is known as the \textbf{multi-Rees algebra} of $I_1,\dots,I_r$ and is defined as the $R-$subalgebra 
\[\mcR(M) := R[I_1t_1,\dots,I_rt_r]= \bigoplus_{k_i\geq 0} I_1^{k_1}\dots I_r^{k_r} t_1^{k_1}\dots t_r^{k_r} \]
of the polynomial ring $R[t_1,\dots,t_r]$. The multi-Rees algebra allows one to study all possible products of ideals in a given family, whereas the ordinary Rees algebra ($r=1$) allows one to study all powers of a single ideal. 

For each $1\leq i\leq r$, let $f_{i,1},\dots,f_{i,n_i}$ denote a minimal generating set of the ideal $I_i$. Let $S = R[T_{1,1},T_{1,2},\dots, T_{r,n_r}]$ be a multigraded polynomial ring by setting $\deg(T_{i,j}) = e_i$, for $e_i$ the usual $i-$th unit vector in $\mbbZ^r$. Consider the multihomogeneous surjection \[
\Psi: S \twoheadrightarrow \mcR(M) = R[I_1t_1,\dots I_rt_r], \quad \text{given by }\quad T_{i,j}\mapsto f_{i,j}t_i. 
\] The multigraded ideal $\mcA = \ker \Psi\subset S$ is known as the \textbf{defining ideal} of $\mcR(M)$. Our main focus in this section is to extend \cref{thm:SylvFormMainThm} to the multi-Rees algebra providing an algorithm that explicitly describes the defining ideal $\mcA$ of $\mcR(M)$ for a family of monomial ideals.

Since the family we are considering consists of monomial ideals, then all possible products within the family are monomial ideals. Therefore, there is a set of (\textit{multigraded}) reduced Koszul relations that generate the defining ideal $\mcA$ which we describe below.

Recall that for the ordinary Rees algebra, we defined a reduced Koszul relation $E_{\mbfa,\mbfb}$ for some sequences $\mbfa$ and $\mbfb$ of the same length. To extend this notion, we instead consider multi-sequences $\mbfa = (\al_1, \dots, \al_r)$ and $\mbfb = (\be_1,\dots,\be_r)$ such that each $\al_i,\be_i$ are (possibly empty) sequences of indices in $\{(i,1),\dots,(i,r_i)\}$ of the same length. In this case, we say $\mbfa$ and $\mbfb$ are the same length. As before, we let $f_\mbfa$ denote the product $f_{\al_1} \dots f_{\al_r}$ and $T_\mbfa$ the product $T_{\al_1}\dots T_{\al_r}$. Denote by $E_{\mbfa,\mbfb}$ the \textbf{multigraded reduced Koszul relation} on $f_\mbfa$ and $f_\mbfb$ as
\[
\frac{f_\mbfb}{(f_\mbfa,f_\mbfb)}T_\mbfa-\frac{f_\mbfa}{(f_\mbfa,f_\mbfb)}T_\mbfb.
\]
By definition of $\mbfa$ and $\mbfb$, the equation $E_{\mbfa,\mbfb}$ is multihomogeneous with respect to the $T-$grading. It is not difficult to check that each multigraded component of the defining ideal, say $\mcA_{(j_1,\dots,j_r)}$, consists of the syzygies of the monomial ideal $I_1^{j_1}\dots I_r^{j_r}$. Therefore, the set \[
\Lambda = \left\{E_{\mbfa,\mbfb} \mid \mbfa,\mbfb \text{ multi-sequences of the same length}\right\}
\] generates the defining ideal $\mcA$ of $\mcR(M)$.

This suggests that our techniques and previous discussion on the ordinary Rees algebra make it possible to systematically study the multi-Rees algebra of a family of monomial ideals. 

\begin{remark}
    \cref{def:SylvForm} and hence the results of \cref{Sec:SylvForm} are consistent in this multigraded setting. 
\end{remark}

For given multi-sequences $\mathbf{u} = (\mu_1,\dots,\mu_r)$ and $\mathbf{v} = (\nu_1,\dots,\nu_r)$ of the same length, we make the following observation that may be viewed as a multigraded version of \cref{obs:decomp}.

\begin{obs}\label[obs]{obs:multidecomp}
    Let $\mbfa = (\al_1,\dots,\al_r)$ and $\mbfb = (\be_1,\dots,\be_r)$ be multi-sequences such that for each i, $\al_i$ and $\be_i$ are subsequences of $\mu_i$ and $\nu_i$, respectively, of the same length. Write the sequence $\mu_i$ as $(u_{i,1},\dots, u_{i,\ell_i})$ and similarly for $(v_{i,1},\dots,v_{i,\ell_i})$ for $\nu_i$. By \cref{obs:decomp}, we may assume that $\al_i = (u_{i,1},\dots, u_{i,s_i})$ and similarly $\be_i = (v_{i,1},\dots,v_{i,s_i})$ for some $s_i \leq \ell_i$.

    We say $\mbfa$, as above, is a \textbf{proper} multi-subsequence of $\mathbf{u}$ if $\mbfa$ is different from $\mathbf{u}$. That is, that for some $i$, the sequence $\al_i$ is a proper subsequence of $\mu_i$.

    If $\mbfa$ and $\mbfb$ are proper multi-subsequences of $\mathbf{u}$ and $\mathbf{v}$, respectively, then we may define the multi-sequences $\mbfc = (\ga_1,\dots, \ga_r)$ and $\mbfe = (\epsilon_1,\dots, \epsilon_r)$ such that $\ga_i = (u_{i,s_{i}+1},\dots, u_{i,\ell_i})$ and similarly $\epsilon_i = (\nu_{i,s_i+1},\dots,\nu_{i,\ell_i})$. Finally, observe that \[ f_\mathbf{u} = f_\mbfa f_\mbfc,\quad f_\mathbf{v} = f_\mbfb f_\mbfe, \quad \text{and}\quad T_{\mathbf{u}} = T_\mbfa T_\mbfc, \quad T_\mathbf{v} = T_\mbfb T_\mbfe. \]
\end{obs}

We now present our main result of this section.

\begin{thm}
    Let $I_1,\dots,I_r$ be a family of monomial ideals. The defining equations of the multi-Rees algebra $\mcR(I_1,\dots,I_r)$, are obtained recursively via Sylvester forms.
\end{thm}
\begin{proof}
    Let $E_{\mathbf{u},\mathbf{v}}$ be an equation in $\Lambda$ of multidegree $j = (j_1,\dots, j_r)$ for some multi-sequences $\mathbf{u} = (\mu_1,\dots,\mu_r)$ and $\mathbf{v} = (\nu_1,\dots,\nu_r)$. From \cref{obs:multidecomp}, we may consider proper multi-sequences $\mbfa = (\al_1,\dots,\al_r)$ and $\mbfb = (\be_1,\dots,\be_r)$ of $\mathbf{u}$ and $\mathbf{v}$. We define the multi-sequences $\mbfc$ and $\mbfe$ are in \cref{obs:multidecomp}. 
    
    Proceeding as in the proof of \cref{thm:SylvFormMainThm}, it is enough to argue that $E_{\mathbf{u},\mathbf{v}}$ may be realized as the Sylvester form $\Sylv(E_{\mbfa,\mbfb},E_{\mbfc,\mbfe})$. However, this follows by an identical argument to the proof of \cref{thm:SylvFormMainThm}.
\end{proof}

\begin{remark}
    Now that the framework of Sylvester forms has been extended to the multi-Rees algebra setting, one can directly construct an analog of \cref{algo:GenSet}. For the ordinary Rees algebra, we were able to refine our recursive procedure to bound the relation-type and in some cases completely describe the defining ideal. In principle, the same can be done for the more obscure multi-Rees algebra.
\end{remark}
\end{section}

\subsection*{Acknowledgments}
The author thanks Claudia Polini and Bernd Ulrich for their guidance and support. The author also thanks Matt Weaver, Louiza Fouli, and Vinh Nguyen for helpful conversations. Computations with Macaulay2 \cite{M2} were essential and provided several valuable insights.

\subsection*{AI Declaration} This project was done in the traditional way --- free of any AI-assistance. 

\bibliographystyle{abbrv}
\bibliography{refs.bib}

@article {FL,
    AUTHOR = {Fouli, Louiza and Lin, Kuei-Nuan},
     TITLE = {Rees algebras of square-free monomial ideals},
   JOURNAL = {J. Commut. Algebra},
  FJOURNAL = {Journal of Commutative Algebra},
    VOLUME = {7},
      YEAR = {2015},
    NUMBER = {1},
     PAGES = {25--54},
      ISSN = {1939-0807,1939-2346},
   MRCLASS = {13F20 (05E40 13A30)},
  MRNUMBER = {3316984},
MRREVIEWER = {Hamid\ Kulosman},
       DOI = {10.1216/JCA-2015-7-1-25},
       URL = {https://doi-org.proxy.library.nd.edu/10.1216/JCA-2015-7-1-25},
}

@incollection {AF,
    AUTHOR = {Alilooee, Ali and Faridi, Sara},
     TITLE = {When is a squarefree monomial ideal of linear type?},
 BOOKTITLE = {Commutative algebra and noncommutative algebraic geometry.
              {V}ol. {II}},
    SERIES = {Math. Sci. Res. Inst. Publ.},
    VOLUME = {68},
     PAGES = {1--18},
 PUBLISHER = {Cambridge Univ. Press, New York},
      YEAR = {2015},
      ISBN = {978-1-107-14972-4},
   MRCLASS = {13F20},
  MRNUMBER = {3496858},
MRREVIEWER = {Imran\ Anwar},
}

@article {RS,
    AUTHOR = {Ramkumar, Ritvik and Sammartano, Alessio},
     TITLE = {On {R}ees algebras of 2-determinantal ideals},
   JOURNAL = {J. Lond. Math. Soc. (2)},
  FJOURNAL = {Journal of the London Mathematical Society. Second Series},
    VOLUME = {109},
      YEAR = {2024},
    NUMBER = {1},
     PAGES = {Paper No. e12821, 31},
      ISSN = {0024-6107,1469-7750},
   MRCLASS = {13A30 (05E40 13C40 13D10 13F55 13H10 13P10 14C05)},
  MRNUMBER = {4680203},
MRREVIEWER = {Dumitru\ Ioan\ Stamate},
       DOI = {10.1112/jlms.12821},
       URL = {https://doi-org.proxy.library.nd.edu/10.1112/jlms.12821},
}

@article {S,
    AUTHOR = {Sammartano, Alessio},
     TITLE = {Blowup algebras of rational normal scrolls},
   JOURNAL = {Trans. Amer. Math. Soc.},
  FJOURNAL = {Transactions of the American Mathematical Society},
    VOLUME = {373},
      YEAR = {2020},
    NUMBER = {2},
     PAGES = {797--818},
      ISSN = {0002-9947,1088-6850},
   MRCLASS = {13A30 (05E45 13C40 13D02 13P10 14J40 14M12)},
  MRNUMBER = {4068250},
MRREVIEWER = {Parangama\ Sarkar},
       DOI = {10.1090/tran/7689},
       URL = {https://doi-org.proxy.library.nd.edu/10.1090/tran/7689},
}

@article {C-RPU,
    AUTHOR = {Cid-Ruiz, Yairon and Polini, Claudia and Ulrich, Bernd},
     TITLE = {Generalized {J}ouanolou duality, weakly {G}orenstein rings,
              and applications to blowup algebras},
   JOURNAL = {J. Reine Angew. Math.},
  FJOURNAL = {Journal f\"ur die Reine und Angewandte Mathematik. [Crelle's
              Journal]},
    VOLUME = {826},
      YEAR = {2025},
     PAGES = {225--270},
      ISSN = {0075-4102,1435-5345},
   MRCLASS = {13H10 (13A30)},
  MRNUMBER = {4959573},
       DOI = {10.1515/crelle-2025-0039},
       URL = {https://doi-org.proxy.library.nd.edu/10.1515/crelle-2025-0039},
}

@article {MU,
    AUTHOR = {Morey, Susan and Ulrich, Bernd},
     TITLE = {Rees algebras of ideals with low codimension},
   JOURNAL = {Proc. Amer. Math. Soc.},
  FJOURNAL = {Proceedings of the American Mathematical Society},
    VOLUME = {124},
      YEAR = {1996},
    NUMBER = {12},
     PAGES = {3653--3661},
      ISSN = {0002-9939,1088-6826},
   MRCLASS = {13A30 (13C14 13H10)},
  MRNUMBER = {1343713},
MRREVIEWER = {Santiago\ Zarzuela Armengou},
       DOI = {10.1090/S0002-9939-96-03470-3},
       URL = {https://doi-org.proxy.library.nd.edu/10.1090/S0002-9939-96-03470-3},
}

@article {UV,
    AUTHOR = {Ulrich, Bernd and Vasconcelos, Wolmer V.},
     TITLE = {The equations of {R}ees algebras of ideals with linear
              presentation},
   JOURNAL = {Math. Z.},
  FJOURNAL = {Mathematische Zeitschrift},
    VOLUME = {214},
      YEAR = {1993},
    NUMBER = {1},
     PAGES = {79--92},
      ISSN = {0025-5874,1432-1823},
   MRCLASS = {13A30 (13E05 13H10)},
  MRNUMBER = {1234599},
MRREVIEWER = {C.\ P. L. Rhodes},
       DOI = {10.1007/BF02572392},
       URL = {https://doi-org.proxy.library.nd.edu/10.1007/BF02572392},
}

@article {KPU,
    AUTHOR = {Kustin, Andrew R. and Polini, Claudia and Ulrich, Bernd},
     TITLE = {The equations defining blowup algebras of height three
              {G}orenstein ideals},
   JOURNAL = {Algebra Number Theory},
  FJOURNAL = {Algebra \& Number Theory},
    VOLUME = {11},
      YEAR = {2017},
    NUMBER = {7},
     PAGES = {1489--1525},
      ISSN = {1937-0652,1944-7833},
   MRCLASS = {13A30 (13D02 13D45 13H15)},
  MRNUMBER = {3697146},
MRREVIEWER = {Irena\ Swanson},
       DOI = {10.2140/ant.2017.11.1489},
       URL = {https://doi-org.proxy.library.nd.edu/10.2140/ant.2017.11.1489},
}

@article {V,
    AUTHOR = {Villarreal, Rafael H.},
     TITLE = {Rees algebras of edge ideals},
   JOURNAL = {Comm. Algebra},
  FJOURNAL = {Communications in Algebra},
    VOLUME = {23},
      YEAR = {1995},
    NUMBER = {9},
     PAGES = {3513--3524},
      ISSN = {0092-7872,1532-4125},
   MRCLASS = {13A30},
  MRNUMBER = {1335312},
MRREVIEWER = {Ngo Viet Trung},
       DOI = {10.1080/00927879508825412},
       URL = {https://doi-org.proxy.library.nd.edu/10.1080/00927879508825412},
}

@book {T,
    AUTHOR = {Taylor, Diana Kahn},
     TITLE = {I{DEALS} {GENERATED} {BY} {MONOMIALS} {IN} {AN}
              {R}-{SEQUENCE}},
      NOTE = {Thesis (Ph.D.)--The University of Chicago},
 PUBLISHER = {ProQuest LLC, Ann Arbor, MI},
      YEAR = {1966},
     PAGES = {(no paging)},
   MRCLASS = {99-05},
  MRNUMBER = {2611561},
       URL =
              {http://gateway.proquest.com/openurl?url_ver=Z39.88-2004&rft_val_fmt=info:ofi/fmt:kev:mtx:dissertation&res_dat=xri:pqdiss&rft_dat=xri:pqdiss:T-13006},
}

@article {Shen,
    AUTHOR = {Shen, Yi-Huang},
     TITLE = {On a class of squarefree monomial ideals of linear type},
   JOURNAL = {J. Commut. Algebra},
  FJOURNAL = {Journal of Commutative Algebra},
    VOLUME = {7},
      YEAR = {2015},
    NUMBER = {1},
     PAGES = {125--147},
      ISSN = {1939-0807,1939-2346},
   MRCLASS = {13F20 (05C38 13A30)},
  MRNUMBER = {3316988},
MRREVIEWER = {Amir\ Mafi},
       DOI = {10.1216/JCA-2015-7-1-125},
       URL = {https://doi-org.proxy.library.nd.edu/10.1216/JCA-2015-7-1-125},
}

@article {BST,
    AUTHOR = {Burity, Ricardo and Simis, Aron and Toh\u{a}neanu, Stefan O.},
     TITLE = {On a conjecture of {V}asconcelos via {S}ylvester forms},
   JOURNAL = {J. Symbolic Comput.},
  FJOURNAL = {Journal of Symbolic Computation},
    VOLUME = {77},
      YEAR = {2016},
     PAGES = {39--62},
      ISSN = {0747-7171,1095-855X},
   MRCLASS = {13A30 (13F20 13H10)},
  MRNUMBER = {3490460},
MRREVIEWER = {Shreedevi\ Kalyani\ Masuti},
       DOI = {10.1016/j.jsc.2016.01.005},
       URL = {https://doi-org.proxy.library.nd.edu/10.1016/j.jsc.2016.01.005},
}

@article {ST,
    AUTHOR = {Simis, Aron and Toh\u{a}neanu, Stefan O.},
     TITLE = {The ubiquity of {S}ylvester forms in almost complete
              intersections},
   JOURNAL = {Collect. Math.},
  FJOURNAL = {Collectanea Mathematica},
    VOLUME = {66},
      YEAR = {2015},
    NUMBER = {1},
     PAGES = {1--31},
      ISSN = {0010-0757,2038-4815},
   MRCLASS = {13A30 (13D02 13H10 14E07)},
  MRNUMBER = {3295062},
MRREVIEWER = {Alessio\ Sammartano},
       DOI = {10.1007/s13348-014-0122-y},
       URL = {https://doi-org.proxy.library.nd.edu/10.1007/s13348-014-0122-y},
}

@article {CHW,
    AUTHOR = {Cox, David and Hoffman, J. William and Wang, Haohao},
     TITLE = {Syzygies and the {R}ees algebra},
   JOURNAL = {J. Pure Appl. Algebra},
  FJOURNAL = {Journal of Pure and Applied Algebra},
    VOLUME = {212},
      YEAR = {2008},
    NUMBER = {7},
     PAGES = {1787--1796},
      ISSN = {0022-4049,1873-1376},
   MRCLASS = {13D02 (13A30 14C20 14Q05)},
  MRNUMBER = {2400743},
MRREVIEWER = {Carlos\ Galindo},
       DOI = {10.1016/j.jpaa.2007.11.006},
       URL = {https://doi-org.proxy.library.nd.edu/10.1016/j.jpaa.2007.11.006},
}

@Misc{M2,
          author = {Grayson, Daniel R. and Stillman, Michael E.},
          title = {Macaulay2, a software system for research in algebraic geometry},
          howpublished = {Available at \url{http://www2.macaulay2.com}}
        }

@article {HSV,
    AUTHOR = {Hong, Jooyoun and Simis, Aron and Vasconcelos, Wolmer V.},
     TITLE = {On the homology of two-dimensional elimination},
   JOURNAL = {J. Symbolic Comput.},
  FJOURNAL = {Journal of Symbolic Computation},
    VOLUME = {43},
      YEAR = {2008},
    NUMBER = {4},
     PAGES = {275--292},
      ISSN = {0747-7171,1095-855X},
   MRCLASS = {14E05 (13A30)},
  MRNUMBER = {2402032},
MRREVIEWER = {Huy\ T\`ai\ H\`a},
       DOI = {10.1016/j.jsc.2007.10.010},
       URL = {https://doi-org.proxy.library.nd.edu/10.1016/j.jsc.2007.10.010},
}

@article {Raicu,
    AUTHOR = {Raicu, Claudiu},
     TITLE = {Regularity of {$S_n$}-invariant monomial ideals},
   JOURNAL = {J. Combin. Theory Ser. A},
  FJOURNAL = {Journal of Combinatorial Theory. Series A},
    VOLUME = {177},
      YEAR = {2021},
     PAGES = {Paper No. 105307, 34},
      ISSN = {0097-3165,1096-0899},
   MRCLASS = {13F20 (13C14 13D45)},
  MRNUMBER = {4136641},
MRREVIEWER = {Majid\ Eghbali},
       DOI = {10.1016/j.jcta.2020.105307},
       URL = {https://doi-org.proxy.library.nd.edu/10.1016/j.jcta.2020.105307},
}

@article {CPWII,
    AUTHOR = {Costantini, Alessandra and Price, III, Edward F. and Weaver,
              Matthew},
     TITLE = {On {R}ees algebras of ideals and modules with weak residual
              conditions},
   JOURNAL = {J. Algebra},
  FJOURNAL = {Journal of Algebra},
    VOLUME = {690},
      YEAR = {2026},
     PAGES = {202--236},
      ISSN = {0021-8693,1090-266X},
   MRCLASS = {13A30 (13H10)},
  MRNUMBER = {4988158},
       DOI = {10.1016/j.jalgebra.2025.10.043},
       URL = {https://doi-org.proxy.library.nd.edu/10.1016/j.jalgebra.2025.10.043},
}

@article {CPWI,
    AUTHOR = {Costantini, Alessandra and Price, III, Edward F. and Weaver,
              Matthew},
     TITLE = {On {R}ees algebras of linearly presented ideals and modules},
   JOURNAL = {Collect. Math.},
  FJOURNAL = {Collectanea Mathematica},
    VOLUME = {76},
      YEAR = {2025},
    NUMBER = {3},
     PAGES = {455--475},
      ISSN = {0010-0757,2038-4815},
   MRCLASS = {13A30},
  MRNUMBER = {4950309},
       DOI = {10.1007/s13348-024-00440-0},
       URL = {https://doi-org.proxy.library.nd.edu/10.1007/s13348-024-00440-0},
}

@article {CD,
    AUTHOR = {Cortadellas Ben\'itez, Teresa and D'Andrea, Carlos},
     TITLE = {The {R}ees algebra of a monomial plane parametrization},
   JOURNAL = {J. Symbolic Comput.},
  FJOURNAL = {Journal of Symbolic Computation},
    VOLUME = {70},
      YEAR = {2015},
     PAGES = {71--105},
      ISSN = {0747-7171,1095-855X},
   MRCLASS = {13A30 (05E45 13D02 13P10 14H50 68W30)},
  MRNUMBER = {3320795},
MRREVIEWER = {Ngo Viet Trung},
       DOI = {10.1016/j.jsc.2014.09.026},
       URL = {https://doi-org.proxy.library.nd.edu/10.1016/j.jsc.2014.09.026},
}

@article {HSVII,
    AUTHOR = {Hong, Jooyoun and Simis, Aron and Vasconcelos, Wolmer V.},
     TITLE = {Extremal {R}ees algebras},
   JOURNAL = {J. Commut. Algebra},
  FJOURNAL = {Journal of Commutative Algebra},
    VOLUME = {5},
      YEAR = {2013},
    NUMBER = {2},
     PAGES = {231--267},
      ISSN = {1939-0807,1939-2346},
   MRCLASS = {13B10 (13A30)},
  MRNUMBER = {3096902},
MRREVIEWER = {Abbas\ Nasrollah\ Nejad},
       DOI = {10.1216/jca-2013-5-2-231},
       URL = {https://doi-org.proxy.library.nd.edu/10.1216/jca-2013-5-2-231},
}

@article {LS,
    AUTHOR = {Lin, Kuei-Nuan and Shen, Yi-Huang},
     TITLE = {On the conjecture of {V}asconcelos for {A}rtinian almost
              complete intersection monomial ideals},
   JOURNAL = {Nagoya Math. J.},
  FJOURNAL = {Nagoya Mathematical Journal},
    VOLUME = {243},
      YEAR = {2021},
     PAGES = {263--277},
      ISSN = {0027-7630,2152-6842},
   MRCLASS = {13A30 (13D02 13H10 13P10)},
  MRNUMBER = {4298662},
MRREVIEWER = {Dinh\ Thanh\ Trung},
       DOI = {10.1017/nmj.2019.42},
       URL = {https://doi-org.proxy.library.nd.edu/10.1017/nmj.2019.42},
}

@article {C-R,
    AUTHOR = {Cid-Ruiz, Yairon},
     TITLE = {Regularity and {G}r\"obner bases of the {R}ees algebra of edge
              ideals of bipartite graphs},
   JOURNAL = {Matematiche (Catania)},
  FJOURNAL = {Le Matematiche},
    VOLUME = {73},
      YEAR = {2018},
    NUMBER = {2},
     PAGES = {279--296},
      ISSN = {0373-3505,2037-5298},
   MRCLASS = {13A30 (05C25 13P10)},
  MRNUMBER = {3884545},
MRREVIEWER = {Mehrdad\ Nasernejad},
       DOI = {10.4418/2018.73.2.4},
       URL = {https://doi-org.proxy.library.nd.edu/10.4418/2018.73.2.4},
}

@article {HH,
    AUTHOR = {Herzog, J\"urgen and Hibi, Takayuki},
     TITLE = {Matching numbers and the regularity of the {R}ees algebra of
              an edge ideal},
   JOURNAL = {Ann. Comb.},
  FJOURNAL = {Annals of Combinatorics},
    VOLUME = {24},
      YEAR = {2020},
    NUMBER = {3},
     PAGES = {577--586},
      ISSN = {0218-0006,0219-3094},
   MRCLASS = {13H10 (05E40 13D02)},
  MRNUMBER = {4151631},
MRREVIEWER = {Jorge\ Neves},
       DOI = {10.1007/s00026-020-00499-z},
       URL = {https://doi-org.proxy.library.nd.edu/10.1007/s00026-020-00499-z},
}

@incollection {BBH,
    AUTHOR = {Banerjee, Arindam and Beyarslan, Selvi Kara and Huy T\`ai,
              H\`a},
     TITLE = {Regularity of edge ideals and their powers},
 BOOKTITLE = {Advances in algebra},
    SERIES = {Springer Proc. Math. Stat.},
    VOLUME = {277},
     PAGES = {17--52},
 PUBLISHER = {Springer, Cham},
      YEAR = {2019},
      ISBN = {978-3-030-11521-0; 978-3-030-11520-3},
   MRCLASS = {13F20 (05C65 05E40)},
  MRNUMBER = {3922638},
MRREVIEWER = {Bethany\ Ann\ Kubik},
       DOI = {10.1007/978-3-030-11521-0\_2},
       URL = {https://doi-org.proxy.library.nd.edu/10.1007/978-3-030-11521-0_2},
}

@article {JASY,
    AUTHOR = {Jayanthan, A. V. and Amin Seyed Fakhari, Seyed and Swanson,
              Irena and Yassemi, Siamak},
     TITLE = {Induced matching, ordered matching and {C}astelnuovo-{M}umford
              regularity of bipartite graphs},
   JOURNAL = {Algebr. Comb.},
  FJOURNAL = {Algebraic Combinatorics},
    VOLUME = {9},
      YEAR = {2026},
    NUMBER = {1},
     PAGES = {41--50},
      ISSN = {2589-5486},
   MRCLASS = {05E40 (13A70 13D02)},
  MRNUMBER = {5039059},
       DOI = {10.5802/alco.461},
       URL = {https://doi-org.proxy.library.nd.edu/10.5802/alco.461},
}

@article {H,
    AUTHOR = {Huneke, Craig},
     TITLE = {On the symmetric and {R}ees algebra of an ideal generated by a
              {$d$}-sequence},
   JOURNAL = {J. Algebra},
  FJOURNAL = {Journal of Algebra},
    VOLUME = {62},
      YEAR = {1980},
    NUMBER = {2},
     PAGES = {268--275},
      ISSN = {0021-8693},
   MRCLASS = {13D99 (13H10)},
  MRNUMBER = {563225},
MRREVIEWER = {J.\ Ohm},
       DOI = {10.1016/0021-8693(80)90179-9},
       URL = {https://doi-org.proxy.library.nd.edu/10.1016/0021-8693(80)90179-9},
}

@book {HHBook,
    AUTHOR = {Herzog, J\"urgen and Hibi, Takayuki},
     TITLE = {Monomial ideals},
    SERIES = {Graduate Texts in Mathematics},
    VOLUME = {260},
 PUBLISHER = {Springer-Verlag London, Ltd., London},
      YEAR = {2011},
     PAGES = {xvi+305},
      ISBN = {978-0-85729-105-9},
   MRCLASS = {13D02 (05E40 13D40 13F55 13P10)},
  MRNUMBER = {2724673},
MRREVIEWER = {Rahim\ Zaare-Nahandi},
       DOI = {10.1007/978-0-85729-106-6},
       URL = {https://doi-org.proxy.library.nd.edu/10.1007/978-0-85729-106-6},
}

@article {CDG,
    AUTHOR = {Costantini, A. and Drabkin, B. and Guerrieri, L.},
     TITLE = {Rees algebras of ideals of star configurations},
   JOURNAL = {Linear Algebra Appl.},
  FJOURNAL = {Linear Algebra and its Applications},
    VOLUME = {645},
      YEAR = {2022},
     PAGES = {91--122},
      ISSN = {0024-3795,1873-1856},
   MRCLASS = {13A30 (13A02 13F65)},
  MRNUMBER = {4398438},
MRREVIEWER = {Kuei-Nuan\ Lin},
       DOI = {10.1016/j.laa.2022.03.009},
       URL = {https://doi-org.proxy.library.nd.edu/10.1016/j.laa.2022.03.009},
}

@article {LP,
    AUTHOR = {Lin, Kuei-Nuan and Polini, Claudia},
     TITLE = {Rees algebras of truncations of complete intersections},
   JOURNAL = {J. Algebra},
  FJOURNAL = {Journal of Algebra},
    VOLUME = {410},
      YEAR = {2014},
     PAGES = {36--52},
      ISSN = {0021-8693,1090-266X},
   MRCLASS = {13A30 (13D02 13F20 13P10)},
  MRNUMBER = {3201047},
MRREVIEWER = {Hamid\ Kulosman},
       DOI = {10.1016/j.jalgebra.2014.03.022},
       URL = {https://doi-org.proxy.library.nd.edu/10.1016/j.jalgebra.2014.03.022},
}

@article {CLS,
    AUTHOR = {Cox, David A. and Lin, Kuei-Nuan and Sosa, Gabriel},
     TITLE = {Multi-{R}ees algebras and toric dynamical systems},
   JOURNAL = {Proc. Amer. Math. Soc.},
  FJOURNAL = {Proceedings of the American Mathematical Society},
    VOLUME = {147},
      YEAR = {2019},
    NUMBER = {11},
     PAGES = {4605--4616},
      ISSN = {0002-9939,1088-6826},
   MRCLASS = {13A30 (37E99 92C42)},
  MRNUMBER = {4011498},
MRREVIEWER = {Catalin\ Ciuperca},
       DOI = {10.1090/proc/14579},
       URL = {https://doi-org.proxy.library.nd.edu/10.1090/proc/14579},
}

@article {DJ,
    AUTHOR = {DiPasquale, Michael and Jabbar Nezhad, Babak},
     TITLE = {Koszul multi-{R}ees algebras of principal {$L$}-{B}orel
              ideals},
   JOURNAL = {J. Algebra},
  FJOURNAL = {Journal of Algebra},
    VOLUME = {581},
      YEAR = {2021},
     PAGES = {353--385},
      ISSN = {0021-8693,1090-266X},
   MRCLASS = {13A30 (05E40 13H10 13P10)},
  MRNUMBER = {4256901},
MRREVIEWER = {Dumitru\ Ioan\ Stamate},
       DOI = {10.1016/j.jalgebra.2021.03.016},
       URL = {https://doi-org.proxy.library.nd.edu/10.1016/j.jalgebra.2021.03.016},
}

@article {CFGLLLM,
    AUTHOR = {Costantini, Alessandra and Fouli, Louiza and Goel, Kriti and Lin, Kuei-Nuan and Lindo, Haydee and Liske, Whitney and Mostafazadehfard, Maral},
     TITLE = {Algebraic invariants of the special fiber ring of ladder determinantal modules},
   JOURNAL = {To appear Journal of Algebraic Combinatorics},
   YEAR = {2026}
}

@article {HHV,
    AUTHOR = {Herzog, J\"urgen and Hibi, Takayuki and Vladoiu, Marius},
     TITLE = {Ideals of fiber type and polymatroids},
   JOURNAL = {Osaka J. Math.},
  FJOURNAL = {Osaka Journal of Mathematics},
    VOLUME = {42},
      YEAR = {2005},
    NUMBER = {4},
     PAGES = {807--829},
      ISSN = {0030-6126},
   MRCLASS = {05B35 (13A30 13P10)},
  MRNUMBER = {2195995},
MRREVIEWER = {Edward\ B.\ Swartz},
       URL = {http://projecteuclid.org.proxy.library.nd.edu/euclid.ojm/1153494553},
}

@article {PUW,
    AUTHOR = {Polini, Claudia and Ulrich, Bernd and Weaver, Matt},
     TITLE = {Implicit equations of {R}ees algebras via duality and syzygies},
   JOURNAL = {In preparation},
   YEAR = {2026}
}

\end{document}